\documentclass[11pt,a4paper]{article}
\usepackage[margin=27mm]{geometry}
\usepackage{amsmath,amssymb,amsthm}
\usepackage{mathtools}
\usepackage{needspace}
\usepackage{xcolor}
\usepackage{hyperref}
\DeclareRobustCommand{\revision}[1]{\textcolor{black}{#1}}
\usepackage{setspace}
\hypersetup{colorlinks=true,linkcolor=blue,citecolor=blue,urlcolor=blue,
  pdftitle={Two-Parameter Green's Function Estimates for Two-Dimensional MHD near Couette Flow},
  pdfauthor={Jie Qi, Lijuan Wang, Weike Wang}}
\numberwithin{equation}{section}
\newtheorem{theorem}{Theorem}[section]
\newtheorem{lemma}[theorem]{Lemma}
\newtheorem{proposition}{Proposition}[section]

\newcommand{\R}{\mathbb R}
\newcommand{\T}{\mathbb T}
\newcommand{\ii}{\mathrm i}
\newcommand{\Id}{I_2}
\newcommand{\Rh}{\textcolor{black}{\widehat {\mathbf{R}}}}
\newcommand{\Gh}{\textcolor{black}{\widehat {\mathbf{G}}}}
\newcommand{\Eh}{\textcolor{black}{\widehat{\mathbf{E}}}}
\newcommand{\NL}{\mathcal N}
\newcommand{\dd}{\,\mathrm d}
\newcommand{\norm}[1]{\left\| #1 \right\|}
\newcommand{\abs}[1]{\left| #1 \right|}

\DeclareMathOperator{\curl}{curl}

\newcommand{\w}{\mathbf{w}}
\newcommand{\Div}{\operatorname{div}}
\newcommand{\XV}{\mathcal{X}}

\allowdisplaybreaks[2]
\title{Nonlinear Stability for Two-Dimensional MHD near Couette Flow on the Whole Plane}
\author{Jie Qi$^{1}$ \and Lijuan Wang$^{2,*}$ \and Weike Wang$^{3}$}
\date{}
\hypersetup{pdftitle={Two-Parameter Green's Functions and Nonlinear Stability for Two-Dimensional MHD near Couette Flow on the Whole Plane},pdfauthor={Jie Qi, Lijuan Wang, Weike Wang}}
\begin{document}
\maketitle
\begin{center}\small
\vspace{-\baselineskip}
$^1$ School of Mathematical Sciences, Key Laboratory of Intelligent Computing and Applications\\
(Ministry of Education), Tongji University, Siping Road 1239, Shanghai 200092, China\\
$^2$ Shanghai University of International Business and Economics, Shanghai 201620, China\\
$^3$ Shanghai Jiao Tong University, Shanghai 200240, China\\
$^*$ Corresponding author
\end{center}
\begin{abstract}
We investigate the stability of solutions to the Cauchy problem for the two-dimensional incompressible magnetohydrodynamic equations near Couette flow when the viscosity and magnetic diffusivity are both equal to \(\nu\).
Our analytical framework is based on the construction of a two-parameter Green's function, which we use to introduce three types of propagation paths, namely incoming paths, outgoing paths, and paths that cross the critical time.
We innovatively derive separate estimates for the two-parameter Green's function along three different dimensions, namely components, propagation paths, and frequencies.
This yields refined estimates for the Green's function that meet different requirements.
Combining these estimates with the structure of the nonlinear terms in Fourier space, we prove global existence, uniqueness, and algebraic decay of the solution when the weighted norm \(\mathcal I\) of the initial vorticity and current satisfies \(\mathcal I\le c_\beta\nu^{7/6}/(1+|\log\nu|)\).
\end{abstract}

\section{Introduction}\label{sec:introduction}

In incompressible magnetohydrodynamics (MHD), the velocity of a conducting fluid transports and stretches the magnetic field, while the field acts back on the fluid through magnetic tension. In Alfv\'en units the total velocity \(u\), magnetic field \(B\), and total pressure \(P\) satisfy
\begin{equation}\label{eq:mhd}
	\begin{cases}
		\partial_\tau u+(u\cdot\nabla)u-(B\cdot\nabla)B-\nu\Delta u+\nabla P=0,\\
		\partial_\tau B+(u\cdot\nabla)B-(B\cdot\nabla)u-\nu\Delta B=0,\\
		\nabla\cdot u=\nabla\cdot B=0,\\
		u(0)=u_0,\quad B(0)=B_0,\quad
		\nabla\cdot u_0=\nabla\cdot B_0=0,
	\end{cases}
	\qquad (x,y)\in\R^2,\ \tau>0.
\end{equation}

Here \(\tau\) denotes physical time, and the common coefficient \(\nu>0\) represents viscosity and magnetic diffusivity. The pressure includes the magnetic pressure and enforces the velocity divergence constraint. Classical results on the well-posedness of viscous and resistive MHD go back to Sermange and Temam \cite{SermangeTemam1983}. The stability question studied here concerns a background with nonzero shear and a constant magnetic field, and asks for bounds with explicit dependence on \(\nu\).

Fix $\beta\in\R\setminus\{0\}$ and let
\begin{equation*}\label{eq:equilibrium}
 u_*=(y,0)^{\mathsf T},\qquad B_*=(\beta,0)^{\mathsf T},
 \qquad P_*=P_0,\quad \beta\in\R\setminus\{0\},
\end{equation*}
where \(P_0\) is constant. The triple $(u_*,B_*,P_*)$ is a steady solution of \eqref{eq:mhd}. 
 Define the perturbations
\begin{equation}\label{eq:4.3}
	v=u-u_*,\qquad b=B-B_*,\qquad \pi=P-P_0.
\end{equation}
Substituting \eqref{eq:4.3} into \eqref{eq:mhd} and writing
\[
e_1=\begin{pmatrix}1\\0\end{pmatrix},\qquad
v=(v^1,v^2)^{\mathsf T},\qquad
b=(b^1,b^2)^{\mathsf T},
\]
we obtain perturbation equations satisfy
\begin{equation}\label{eq:perturbation}
	\begin{cases}
		\partial_\tau v+y\partial_x v+v^2 e_1-\beta\partial_x b-\nu\Delta v
		+\nabla\pi=-(v\cdot\nabla)v+(b\cdot\nabla)b,\\
		\partial_\tau b+y\partial_x b-b^2 e_1-\beta\partial_x v-\nu\Delta b
		=-(v\cdot\nabla)b+(b\cdot\nabla)v,\\
		\nabla\cdot v=\nabla\cdot b=0,\\
		v(0)=v_0:=u_0-u_*,
		\quad b(0)=b_0:=B_0-B_*.
	\end{cases}
\end{equation}
Applying $\nabla^\perp\cdot$ to \eqref{eq:perturbation} and using
$\nabla\cdot v=\nabla\cdot b=0$, we obtain
\begin{equation}\label{eq:nonlinear-physical}
	\begin{cases}
		\partial_\tau\omega+y\partial_x\omega-\beta\partial_x j-\nu\Delta\omega
		=\mathcal{N}^\omega(v,b),\\
		\partial_\tau j+y\partial_x j-\beta\partial_x\omega-\nu\Delta j
		+2\partial_{xy} \Delta^{-1} j=\mathcal{N}^j(v,b),\\
		\omega(0)=\omega_0:=\nabla^\perp\cdot v_0,
		\quad j(0)=j_0:=\nabla^\perp\cdot b_0,
	\end{cases}
\end{equation}
where
\begin{equation}\label{eq:nonlinear-definitions}
\revision{\begin{aligned}
\NL^\omega(v,b)
&=-\nabla^\perp\cdot\bigl((v\cdot\nabla)v-(b\cdot\nabla)b\bigr)
 =-\nabla^\perp\cdot\Div(v\otimes v-b\otimes b),\\[6pt]
\NL^j(v,b)
&=-\nabla^\perp\cdot\bigl((v\cdot\nabla)b-(b\cdot\nabla)v\bigr)
 =-\nabla^\perp\cdot\Div(b\otimes v-v\otimes b).
\end{aligned}}
\end{equation}
\revision{Here $\otimes$ denotes the tensor product of vector fields.}

The nonlinear analysis of two-dimensional Navier--Stokes near Couette flow in a horizontally periodic direction established how shear mixing leads to enhanced dissipation and interacts with inviscid damping \cite{BedrossianMasmoudiVicol2016}. For MHD on \(\T\times\R\), Chen and Zi \cite{ChenZi2025} treated shears close to Couette with a sufficiently strong horizontal magnetic field. For equal diffusivities their Sobolev smallness condition has scale \(\nu^{5/6+\delta}\) for fixed \(\delta>0\). Dolce \cite{Dolce2024} introduced symmetric vorticity and current variables and proved stability at scale \(\nu^{2/3}\) for sufficiently regular data when \(|\beta|>1/2\) and \(\mu^2\lesssim\nu/\mu\le1\). Jin, Ren, and Wei \cite{JinRenWei2025} derived linear space--time estimates for every positive field strength and obtained a nonlinear Sobolev stability criterion of size \(c\min\{\nu,\mu\}^{1/2}\) under their parameter assumptions, where \(\mu\) is the magnetic diffusivity. Knobel \cite{Knobel2025} quantified Sobolev stability in the non-resistive limit and identified linear norm inflation in a weak-resistivity regime. Wang and Zhang \cite{WangZhang2026} obtained threshold bounds in several diffusivity regimes on \(\T\times\R\). These estimates use geometries in which the nonzero horizontal wave numbers are separated from zero.

For the whole-plane Navier--Stokes problem, Wang and Wang \cite{WangWang2025} used estimates on the scalar Couette Green's function to obtain algebraic decay and nonlinear stability. Arbon and Bedrossian \cite{ArbonBedrossian2025} proved a nonlinear stability threshold for Couette flow in the two-dimensional Navier--Stokes equations on the whole plane, the half-plane, and the infinite channel, with Navier boundary conditions in the latter two cases. On the plane and half-plane, their frequency-dependent energy estimates distinguish the low-frequency and enhanced-dissipation regimes and require additional control of the initial vorticity at low horizontal frequencies. Li, Liu, and Zhao \cite{LiLiuZhao2026} used frequency-dependent time weights and low-frequency analysis to obtain whole-plane Navier--Stokes thresholds in two Sobolev-type classes. Qi \cite{Qi2027} used Green's function estimates to establish a transition threshold for the two-dimensional fractional Navier--Stokes equations near Couette flow on \(\R^2\) and to quantify the decay due to enhanced dissipation.
For the two-dimensional micropolar equations on \(\R^2\), Qi and Yu \cite{QiYu2026} derived sharp Green's function estimates for the coupled linearized system and used them to establish a stability threshold and optimal \(L^p\) decay rates near Couette flow. G.~Wang and L.~Wang \cite{WangWangBoussinesq2025} used Green's function estimates to establish nonlinear stability of Couette flow for the Boussinesq system on \(\R^2\) under \(H^1\cap L^1\) smallness conditions of order \(\nu^{3/4}\) for the initial vorticity perturbation and \(\nu^{5/4}\) for the initial temperature. In this paper, we study the coupled nonlinear MHD system on \(\R^2\) near Couette flow with a constant nonzero horizontal magnetic field.
We assume that the viscosity and magnetic diffusivity are equal.
We construct a matrix-valued Green's function for the vorticity--current system and derive estimates that control transient growth near critical times and yield algebraic decay.

On $\R^2$, the horizontal Fourier variable is continuous and can
approach zero, so the mixing rate degenerates near $\xi=0$.
There is no uniform spectral gap for all horizontal frequencies.
The magnetic coupling and transient growth further require estimates
that retain both source and output frequencies. Our approach combines
additional low horizontal frequency control on the initial data with
direct estimates of the nonlinear source.

Our analysis first changes to shear coordinates $(X,Y)$ and then
takes the Fourier transform with respect to $(X,Y)$. The dual variable
$(\xi,\eta)$ remains fixed throughout each evolution. The vertical
derivative has a time-dependent Fourier symbol, whose values at the
source and output times must be retained in the estimates. Equal
diffusivities allow us to factor the resulting Green's function into a
scalar diffusion factor and a reaction matrix. The former captures
shear-enhanced diffusion, while the latter describes magnetic coupling
and transient growth, and estimating the latter is both crucial and challenging.
The transformed equations and the two-parameter
Green's functions  are constructed in Section~\ref{sec:green}.

The main innovation of this paper lies in the refined estimates for the reaction matrix and in the way we combine them with the anisotropic scalar diffusion factor (the Gaussian kernel).
We estimate the reaction matrix along three dimensions, namely its individual entries, the propagation paths, and the low- and high-frequency regimes.
We then carefully combine these estimates with the Gaussian kernel to obtain the bounds needed in different settings.
Estimating the nonlinear terms via Duhamel's formula also requires that their structure in Fourier space be compatible with that of the Green's function.
The cancellation between factors arising from the nonlinear terms and those in the Green's function is key to obtaining a favorable transition threshold.
The main difficulty in estimating the individual entries is that the ordinary differential equations governing the reaction matrix in Fourier space have variable coefficients and do not decouple.
We exploit the structure of this system to derive the componentwise estimates in Section~\ref{sec:green} and Appendix~\ref{app:scalar}.
We establish the pathwise estimates and the low- and high-frequency estimates in Section~\ref{sec:global}.
In shear coordinates, we obtain more precise estimates for the Green's function by distinguishing three regimes of dissipation corresponding to outgoing propagation, incoming propagation, and propagation across the critical time.
Only by combining these pathwise estimates with separate estimates at low and high frequencies do we obtain the refined bounds needed here.
This approach can be particularly useful in future studies of more complex Green's functions.

Denote by $U_0=(\curl v_0,\curl b_0)^{\mathsf T}$ the initial
vorticity--current pair. At $t=0$, the shear coordinates agree with
the physical coordinates. The transform $\widehat U_0(\xi,\eta)$
uses the Fourier convention specified in Section~\ref{sec:green}.
Define
\[
 \mathcal I=
 \big\|(1+\xi^2+\eta^2)(1+\xi^{-2})^2
             \widehat U_0(\xi,\eta)\big\|_{L^2_{\xi,\eta}},
 \qquad \theta=\nu^{2/3},
\]
\[
 \w(t)=1+\frac{t}{\theta},\qquad L_\nu=1+|\log\nu|.
\]
Values on the null line $\xi=0$ are immaterial in this norm.
Our main result is the following.

\begin{theorem}\label{thm:main}
Fix \(\beta\ne0\). There exist \(c_\beta,C_\beta>0\) such that, for \(0<\nu\le1\) and real divergence-free initial perturbations \(V_0\in H^1(\R^2)\), the condition
\begin{equation}\label{eq:threshold}
 \mathcal I\le c_\beta\frac{\nu^{7/6}}{L_\nu}
\end{equation}
implies that \eqref{eq:perturbation} has a unique global mild solution
\(V\in C([0,\infty);H^1(\R^2))\). For every \(t\ge0\),
\begin{align}
 \|V(t)\|_{L^2}&\le C_\beta\mathcal I\w(t)^{-1/2},\label{eq:main-velocity}\\
 \|U(t)\|_{L^2}&\le C_\beta\mathcal I[(t+\theta)(1+t)]^{-1/2}.\label{eq:main-curl}
\end{align}
The constants are independent of \(\nu\) and \(t\).
\end{theorem}

The smallness condition is sufficient in the stated weighted initial-data
class. Its low horizontal frequency weight behaves as
$(1+\eta^2)|\xi|^{-4}$. It also controls the $H^1$ norm of the
divergence-free fields recovered from $U_0$. The weighted data class
and the whole-plane geometry must therefore be taken into account
when comparing the result with Sobolev thresholds on $\T\times\R$.
The low-frequency weight is imposed on the initial data. Nonlinear
interactions can generate arbitrarily small horizontal frequencies,
which are estimated directly through the Duhamel integral.

The proof combines componentwise and weighted estimates for the
Green's function. Scalar comparison controls the individual entries,
critical-time bounds connect the incoming and outgoing parts of the
evolution, and a Hermitian symmetrizer treats large-frequency intervals.
Composition gives a global weighted matrix bound. Combining these
estimates with the anisotropic diffusion factor controls the nonlinear
Duhamel integral over short, intermediate, and long time intervals.
The resulting quadratic estimate and the $H^1$ continuation criterion
close the bootstrap argument.

The remainder of this paper is organized as follows.
Section~\ref{sec:green} derives the sheared Fourier system, constructs
the two-parameter Green's function, and estimates its components.
Section~\ref{sec:global} proves the frequency-wise and path-wise
matrix bounds. Section~\ref{sec:main-proof} establishes the linear
and bilinear estimates and completes the nonlinear stability proof.
Appendix~\ref{app:scalar} provides the scalar comparison estimates
used in the component bounds.

\section{The \revision{Green's Function} and Estimation of Its Components}\label{sec:green}
Under the time rescaling $t=\nu\tau$, equation \eqref{eq:nonlinear-physical} becomes
\begin{equation}\label{eq:scaled-system}
\begin{cases}
\partial_t\omega+\nu^{-1}y\partial_x\omega-\beta\nu^{-1}\partial_xj
 -\Delta\omega=\nu^{-1}\NL^\omega,\\[10pt]
\partial_tj+\nu^{-1}y\partial_xj-\beta\nu^{-1}\partial_x\omega
 -\Delta j+2\nu^{-1}\partial_{xy}\Delta^{-1} j=\nu^{-1}\NL^j
\end{cases}\revision{,}
\end{equation}
\revision{where $\NL^\omega$ and $\NL^j$ are the nonlinearities defined in (\ref*{eq:nonlinear-definitions}).}

Introduce the shear coordinates and define
\begin{equation*}\label{eq:shear-transform}
X=x-\frac{ty}{\nu},\qquad Y=y,\qquad
f^\sharp(t,X,Y)=f\left(t,X+\frac{tY}{\nu},Y\right).
\end{equation*}
The chain rule gives
\[
\partial_t f^\sharp
 =\left(\partial_t f+\frac{y}{\nu}\partial_x f\right)^\sharp,
\qquad
(\partial_x f)^\sharp=\partial_X f^\sharp,
\qquad
(\partial_y f)^\sharp
 =\left(\partial_Y-\frac{t}{\nu}\partial_X\right)f^\sharp.
\]
Define
\[
\begin{gathered}
\partial_Y^t=\partial_Y-\frac{t}{\nu}\partial_X,\qquad
\nabla_t=(\partial_X,\partial_Y^t),\qquad
\revision{\Div_t=\nabla_t\cdot,}\\[4pt]
\Delta_t=\partial_X^2+(\partial_Y^t)^2,\qquad
\revision{\nabla_t^\perp=(-\partial_Y^t,\partial_X).}
\end{gathered}
\]
\revision{For a matrix field $F=(F_{ij})$, we define}
$$\revision{
(\Div_t F)_i=\partial_XF_{i1}+\partial_Y^tF_{i2},\qquad i=1,2}$$
\revision{i.e., matrix divergence is taken row by row. The Laplacian transforms as}
\[
(\Delta f)^\sharp=\Delta_t f^\sharp.
\]

In these coordinates, \eqref{eq:scaled-system} becomes
\begin{equation}\label{eq:sheared-system}
\begin{cases}
\displaystyle
\partial_t\omega^\sharp
-\frac{\beta}{\nu}\partial_X j^\sharp
-\Delta_t\omega^\sharp
=\frac{1}{\nu}(\NL^\omega)^\sharp,\\[6pt]
\displaystyle
\partial_tj^\sharp
-\frac{\beta}{\nu}\partial_X\omega^\sharp
-\Delta_tj^\sharp
+\frac{2}{\nu}\partial_X\partial_Y^t\revision{\Delta_t^{-1}} j^\sharp
=\frac{1}{\nu}(\NL^j)^\sharp
\end{cases}\revision{,}
\end{equation}
\revision{where}
\[
\revision{\begin{aligned}
(\NL^\omega)^\sharp
&=-\nabla_t^\perp\cdot\Div_t
\bigl(v^\sharp\otimes v^\sharp-b^\sharp\otimes b^\sharp\bigr),\\[6pt]
(\NL^j)^\sharp
&=-\nabla_t^\perp\cdot\Div_t
\bigl(b^\sharp\otimes v^\sharp-v^\sharp\otimes b^\sharp\bigr).
\end{aligned}}
\]

We now take the Fourier transform with respect to $(X,Y)$:
\[
\widehat{f^\sharp}(t,\xi,\eta)
=\int_{\R^2}
e^{-\ii(X\xi+Y\eta)}f^\sharp(t,X,Y)\,dX\,dY.
\]

Taking the Fourier transform with respect to $(X,Y)$ gives
\begin{equation}\label{eq:fourier-sheared-system}
\begin{cases}
\displaystyle
\partial_t\widehat{\omega^\sharp}
-\frac{\mathrm i\beta\xi}{\nu}\widehat{j^\sharp}
+p_t\widehat{\omega^\sharp}
=\frac{1}{\nu}\widehat{(\NL^\omega)^\sharp},\\[7pt]
\displaystyle
\partial_t\widehat{j^\sharp}
-\frac{\mathrm i\beta\xi}{\nu}\widehat{\omega^\sharp}
+\left(p_t+\frac{2\xi\eta_t}{\nu p_t}\right)
 \widehat{j^\sharp}
=\frac{1}{\nu}\widehat{(\NL^j)^\sharp},
\end{cases}
\end{equation}
where
\[
\eta_t=\eta-\frac{t\xi}{\nu},\qquad
p_t=\xi^2+\eta_t^2.
\]

Define
\begin{align}\label{eq:fourier-ori}
    \widehat{U^\sharp}
=\begin{pmatrix}
\widehat{\omega^\sharp}\\[6pt]
\widehat{j^\sharp}
\end{pmatrix},
\qquad
\widehat{\NL^\sharp}
=\begin{pmatrix}
\widehat{(\NL^\omega)^\sharp}\\[6pt]
\widehat{(\NL^j)^\sharp}
\end{pmatrix}.
\end{align}
Then \eqref{eq:fourier-sheared-system} becomes
\begin{equation}\label{eq:mode-system}
\partial_t\widehat{U^\sharp}
=\left(-p_t I_2+B_\nu(t,\xi,\eta)\right)
 \widehat{U^\sharp}
+\frac{1}{\nu}\widehat{\NL^\sharp},
\end{equation}
with
\begin{equation}\label{eq:B}
B_\nu(t,\xi,\eta)
=
\begin{pmatrix}
0 & \mathrm i\beta\xi/\nu
\\[10pt]
\mathrm i\beta\xi/\nu & -2\xi\eta_t/(\nu p_t)
\end{pmatrix}
=
\begin{pmatrix}
0 & \mathrm i\beta\xi/\nu
\\[10pt]
\mathrm i\beta\xi/\nu & \dot p_t/p_t
\end{pmatrix},
\end{equation}
and
\begin{equation}\label{eq:p-derivative}
\dot p_r=dp_r/dr=-\frac{2\xi\eta_r}{\nu},\qquad
\frac{\dot p_r}{p_r}=-\frac{2z_r}{\nu(1+z_r^2)}.
\end{equation}
where
$z_r=\dfrac{\eta_r}{\xi}=\dfrac{\eta}{\xi}-\dfrac{r}{\nu}$. In what follows, \(z_r\) will serve as an important independent variable.

To study solutions of \eqref{eq:mode-system}, we first derive the Green's function $\Gh(t,s,\xi,\eta)$ associated with its linearized equation, i.e.,
\begin{equation}\label{eq:mode-system-1}
\partial_t \Gh(t,s,\xi,\eta) = \left(-p_t I_2 + B_\nu(t,\xi,\eta)\right) \Gh(t,s,\xi,\eta),
\end{equation}
subject to
$\Gh(s,s,\xi,\eta) = I_2.$

Subsequently, we investigate the properties of the Green's function for the equation.

\subsection{\revision{Duhamel's Formula for the Nonlinear Solution in Fourier Space}}
First, we decompose the Green's function $\Gh(t,s,\xi,\eta)$ as follows:
\begin{equation}\label{eq:factorization}
\Gh(t,s,\xi,\eta)=\Eh(t,s,\xi,\eta)\Rh(t,s,\xi,\eta),
\end{equation}
where the scalar factor and the reaction matrix solve
\begin{align}
\partial_t\Eh(t,s)&=-p_t\Eh(t,s),&\Eh(s,s)&=1,
\label{eq:E-ivp}\\[6pt]
\partial_t\Rh(t,s)&=B_\nu(t)\Rh(t,s),&\Rh(s,s)&=\Id.
\label{eq:R-ivp}
\end{align}
It is obvious that
\begin{equation}\label{eq:E-integral}
\Eh(t,s,\xi,\eta)
=\exp\left\{-\int_s^t\left[\xi^2+\left(\eta-\frac{r\xi}{\nu}\right)^2\right]dr\right\}.
\end{equation}
Write $\Gamma(t,s,\xi,\eta)=\int_s^t p_r dr,$ then we have
$$\qquad \Eh(t,s)=e^{-\Gamma(t,s)},\qquad \Gh(t,s)=\Eh(t,s)\Rh(t,s)=e^{-\Gamma(t,s)}\Rh(t,s).$$
Throughout the paper, the entries of $\Rh$ are arranged as
\begin{equation}\label{eq:matrix-convention}
\Rh=\begin{pmatrix}\textcolor{black}{\widehat{R}_1}&\textcolor{black}{\widehat{R}_3}\\\textcolor{black}{\widehat{R}_2}&\textcolor{black}{\widehat{R}_4}\end{pmatrix}.
\end{equation}

Before formulating the solution representation, we first establish the fundamental algebraic and differential properties of the Green's function \(\Gh(t,s)\). The following proposition summarizes its evolution law, determinant identities, and source-time derivatives, which are essential for the subsequent analysis.

\begin{proposition}[Evolution law]\label{prop:evolution}
For $s\le u\le t$, with the same fixed label in every factor,
\begin{equation}\label{eq:evolution}
\Rh(t,s)=\Rh(t,u)\Rh(u,s),\qquad
\Gh(t,s)=\Gh(t,u)\Gh(u,s).
\end{equation}
Away from $(\xi,\eta)=(0,0)$,
\begin{equation}\label{eq:determinants}
\det\Rh(t,s)=\frac{p_t}{p_s},\qquad
\det\Gh(t,s)=e^{-2\Gamma(t,s)}\frac{p_t}{p_s}.
\end{equation}
the source-time derivatives are
\begin{equation}\label{eq:source-derivatives}
\partial_s\Rh(t,s)=-\Rh(t,s)B_\nu(s),\qquad
\partial_s\Gh(t,s)=-\Gh(t,s)(-p_s\Id+B_\nu(s)).
\end{equation}
In general neither propagator is a function of $t-s$ alone at a fixed label.
\end{proposition}

\begin{proof}
Fix a $(\xi,\eta)\neq (0, 0)$. Since
\[
p_r=\xi^2+\left(\eta-\frac{r\xi}{\nu}\right)^2>0,
\]
the matrices
\[
B_\nu(r)
=
\begin{pmatrix}
0 & i\beta\xi/\nu\\
i\beta\xi/\nu & \dot p_r/p_r
\end{pmatrix},
\qquad
A_\nu(r)=-p_r\Id+B_\nu(r)
\]
are continuous on every finite time interval. Hence their fundamental
matrices exist uniquely and are invertible.

Let $F$ be an invertible fundamental matrix satisfying
\[
F'(r)=B_\nu(r)F(r).
\]
The normalization $\Rh(s,s)=\Id$ and uniqueness give
\begin{equation}\label{eq:R-fundamental-representation}
\Rh(t,s)=F(t)F(s)^{-1}.
\end{equation}
Consequently, for $s\le u\le t$,
\[
\Rh(t,u)\Rh(u,s)
=
F(t)F(u)^{-1}F(u)F(s)^{-1}
=
\Rh(t,s).
\]
Moreover,
\[
\frac{d}{ds}F(s)^{-1}
=
-F(s)^{-1}F'(s)F(s)^{-1}
=
-F(s)^{-1}B_\nu(s),
\]
so
\[
\partial_s\Rh(t,s)
=
-\Rh(t,s)B_\nu(s).
\]

Similarly, if $H$ is an invertible fundamental matrix for
$H'=A_\nu H$, then
\[
\Gh(t,s)=H(t)H(s)^{-1}.
\]
The same calculation yields
\[
\Gh(t,u)\Gh(u,s)=\Gh(t,s)
\]
and
\[
\partial_s\Gh(t,s)
=
-\Gh(t,s)A_\nu(s)
=
-\Gh(t,s)(-p_s\Id+B_\nu(s)).
\]
This proves \eqref{eq:evolution} and
\eqref{eq:source-derivatives}.

For the determinants, Liouville's formula and
$\operatorname{tr}B_\nu(r)=\dot p_r/p_r$ imply
\[
\begin{aligned}
\det\Rh(t,s)
&=
\exp\left(
\int_s^t\operatorname{tr}B_\nu(r)\,dr
\right)\\
&=
\exp\left(
\int_s^t\frac{\dot p_r}{p_r}\,dr
\right)
=
\frac{p_t}{p_s}.
\end{aligned}
\]
Because the matrices are two-dimensional,
\[
\operatorname{tr}A_\nu(r)
=
-2p_r+\frac{\dot p_r}{p_r}.
\]
Thus
\[
\begin{aligned}
\det\Gh(t,s)
&=
\exp\left(
\int_s^t\operatorname{tr}A_\nu(r)\,dr
\right)\\
&=
\exp\left(
-2\int_s^t p_r\,dr
+
\int_s^t\frac{\dot p_r}{p_r}\,dr
\right)\\
&=
e^{-2\Gamma(t,s)}\frac{p_t}{p_s}.
\end{aligned}
\]
This proves \eqref{eq:determinants}.

To verify the shifted-label identities, put $r=s+\theta$ and observe
that
\[
\eta-\frac{(s+\theta)\xi}{\nu}
=
\eta_s-\frac{\theta\xi}{\nu}.
\]
It follows that
\[
B_\nu(s+\theta,\xi,\eta)
=
B_\nu(\theta,\xi,\eta_s),
\qquad
A_\nu(s+\theta,\xi,\eta)
=
A_\nu(\theta,\xi,\eta_s).
\]
Therefore the matrices
\[
\Rh(s+\theta,s,\xi,\eta)
\quad\text{and}\quad
\Rh(\theta,0,\xi,\eta_s)
\]
satisfy the same initial-value problem at $\theta=0$.
Uniqueness gives
\[
\Rh(t,s,\xi,\eta)
=
\Rh(t-s,0,\xi,\eta_s).
\]
The corresponding argument for $A_\nu$ gives
\[
\Gh(t,s,\xi,\eta)
=
\Gh(t-s,0,\xi,\eta_s).
\]

Finally, at a fixed label, the short-time expansions are
\[
\Rh(s+h,s)=\Id+hB_\nu(s)+o(h),
\qquad
\Gh(s+h,s)=\Id+hA_\nu(s)+o(h),
\qquad h\downarrow0.
\]
For $\xi\ne0$, these coefficient matrices generally depend on $s$.
Hence neither propagator is, in general, a function of $t-s$ alone
at a fixed Fourier label.
\end{proof}

With the evolution laws established above, we now derive the integral representation for the nonlinear solution. By employing the two-parameter propagator, we obtain the following exact \revision{Duhamel's formula}.
\begin{proposition}[Exact \revision{Duhamel's Formula}]
If \(\widehat{U^\sharp}\) is a smooth solution to \eqref{eq:mode-system}, then for each frozen frequency \revision{\(\zeta=(\xi,\eta)\)},
\begin{equation}\label{eq:15}
\widehat{U^\sharp}(t, \zeta) = \Gh(t, 0, \zeta) \widehat{U^\sharp}_{0}(\zeta) + \frac{1}{\nu} \int_0^t \Gh(t, s, \zeta) {\widehat{\NL^\sharp}(s, \zeta)}\, \mathrm{d}s.
\end{equation}
\end{proposition}

\begin{proof}
To avoid misrepresenting the non-autonomous linear system as a semigroup, we directly use the two-parameter fundamental solution matrix. Let
\[
\mathcal{L}(t, \zeta) = -p_t(\zeta) I_2 + B_\nu(t, \zeta).
\]
By definition, \(\Gh(t, s, \zeta)\) satisfies
\[
\partial_t \Gh(t, s) = \mathcal{L}(t) \Gh(t, s), \qquad \Gh(s, s) = I_2.
\]
\revision{By (\ref*{eq:source-derivatives}) in Proposition~\ref*{prop:evolution}, we have}
\begin{equation}
\partial_s \Gh(t, s) = -\Gh(t, s) \mathcal{L}(s). \label{eq:16}
\end{equation}
On the other hand, the Fourier form of the nonlinear equation is
\[
\partial_s \widehat{U^\sharp}(s) = \mathcal{L}(s)\widehat{U}(s) + \frac{1}{\nu} {\widehat{\NL^\sharp}}(s).
\]
Thus, by the product rule and \eqref{eq:16},
\begin{align*}
\frac{\mathrm{d}}{\mathrm{d}s} \left( \Gh(t, s)\widehat{U^\sharp}(s) \right)
&= \left(\partial_s \Gh(t, s)\right)\widehat{U^\sharp}(s) + \Gh(t, s)\partial_s \widehat{U^\sharp}(s) \\
&= -\Gh(t, s)\mathcal{L}(s)\widehat{U^\sharp}(s) +\Gh(t, s)\mathcal{L}(s)\widehat{U^\sharp}(s) \\
&\quad + \frac{1}{\nu} \Gh(t, s) {\widehat{\NL^\sharp}}(s) \\
&= \frac{1}{\nu} \Gh(t, s){\widehat{\NL^\sharp}}(s).
\end{align*}
Integrating from \(s=0\) to \(s=t\), and using \(G(t, t) = I_2\), we obtain
\[
\widehat{U^\sharp}(t) - \Gh(t, 0)\widehat{U^\sharp}_0 = \frac{1}{\nu} \int_0^t \Gh(t, s){\widehat{\NL^\sharp}(s)}\, \mathrm{d}s.
\]
This is \eqref{eq:15}. Note that the external factor \(\nu^{-1}\) originates from the rescaled equation itself, and there is no point in this derivation where it can be absorbed into the Green's function.
\end{proof}

\subsection{Estimates for the four components of \texorpdfstring{$\Rh$}{R}}
\label{subsec:components}
\revision{For convenience, we write}
\[
\revision{b=\frac{\beta\xi}{\nu},\qquad
c(t)=\frac{2z_t}{\nu(1+z_t^2)}=-\frac{\dot p_t}{p_t}.}
\]
\revision{We use the notation $b$ and $c(t)$ throughout the paper. With the convention (\ref*{eq:matrix-convention}), the first-row entries $f\in\{\textcolor{black}{\widehat R_1},\textcolor{black}{\widehat R_3}\}$ satisfy the first equation below, while the second-row entries $g\in\{\textcolor{black}{\widehat R_2},\textcolor{black}{\widehat R_4}\}$ satisfy the second:}
\begin{equation}\label{eq:component-second-order}
f''+\revision{c(t)}f'+b^2f=0,\qquad
g''+\revision{c(t)}g'+(b^2+\revision{c'(t)})g=0,
\end{equation}
\revision{here primes denote differentiation with respect to $t$. The initial conditions are prescribed at $t=s$ by $\Rh(s,s)=I_2$ and $\left.\partial_t\Rh(t,s)\right|_{t=s}=B_\nu(s)$.}

Define
\begin{equation}\label{eq:rho}
\rho(z;z_s)=\exp\left(\int_{z_s}^z\frac{u}{1+u^2}\,du\right)
=\sqrt{\frac{1+z^2}{1+z_s^2}},\qquad
\rho(z_t;z_s)=\sqrt{\frac{p_t}{p_s}}.
\end{equation}
Set $\textcolor{black}{\widehat{R}_j}(t,s)=\rho(z_t;z_s)W_j(z_t)$ \revision{($j=1,2,3,4$)} and use
$d/dt=-\nu^{-1}d/d\revision{z_t}$. Then
\begin{align}
W_1''+\left[(\beta\xi)^2-\frac{2z^2-1}{(1+z^2)^2}\right]W_1&=0,
\label{eq:W1}\\[6pt]
W_2''+\left[(\beta\xi)^2-\frac{1}{(1+z^2)^2}\right]W_2&=0,
\label{eq:W2}\\[6pt]
W_3''+\left[(\beta\xi)^2-\frac{2z^2-1}{(1+z^2)^2}\right]W_3&=0,
\label{eq:W3}\\[6pt]
W_4''+\left[(\beta\xi)^2-\frac{1}{(1+z^2)^2}\right]W_4&=0\revision{,}
\label{eq:W4}
\end{align}
\revision{where $W_i$ ($i=1,2,3,4$) are functions of $z$, with $z=z_t$.}
Here and below the primes on scalar functions mean derivatives in $z$.
The initial data are
\begin{align}
W_1(z_s)=1,&\qquad W_1'(z_s)=-\frac{z_s}{1+z_s^2},\label{eq:W1-data}\\[6pt]
W_2(z_s)=0,&\qquad W_2'(z_s)=-\ii\beta\xi,\label{eq:W2-data}\\[6pt]
W_3(z_s)=0,&\qquad W_3'(z_s)=-\ii\beta\xi,\label{eq:W3-data}\\[6pt]
W_4(z_s)=1,&\qquad W_4'(z_s)=\frac{z_s}{1+z_s^2}.\label{eq:W4-data}
\end{align}

We reduce the estimates for $\textcolor{black}{\widehat{R}_j}$, $j=1,2,3,4$, to
those for $W_j$, $j=1,2,3,4$. Note that $W_1$ and $W_3$
satisfy the same equation with different initial data, as do
$W_2$ and $W_4$. As shown below, the estimates for all four
functions can be reduced to estimates for the fundamental
solutions of a single second-order ordinary differential
equation.

Let $\Phi_s(z)$ and $\Psi_s(z)$ be the fundamental solutions of
\begin{equation}\label{eq:scalar-equation-1}
U''(z)+\bigl(a^2-V(z)\bigr)U(z)=0,
\end{equation}
where
\[
a=|\beta\xi|,\qquad V(z)=\frac{1}{(1+z^2)^2},
\]
with initial conditions
\begin{equation}\label{eq:scalar-ivp}
\Phi_s(z_s)=1,\quad \Phi_s'(z_s)=0;
\qquad
\Psi_s(z_s)=0,\quad \Psi_s'(z_s)=1.
\end{equation}
Equation~\eqref{eq:scalar-equation-1} is a second-order ordinary
differential equation with variable coefficients, and obtaining
suitable bounds for its solutions is nontrivial. We first state
the estimates for its fundamental solutions and defer their
proofs to Appendix \ref{app:scalar}.
\begin{proposition}\label{phi-psi}
    For every $a\ge0$ and $z\le z_s$,
\begin{align}
|\Phi_s(z)|&\le1+(z_s-z)\frac{1+\pi|z_s|}{\sqrt{1+z_s^2}},
\label{eq:Phi-value-bound}\\
|\Phi_s'(z)|&\le a+\frac{1+\pi|z_s|}{\sqrt{1+z_s^2}}.
\label{eq:Phi-derivative-bound}
\end{align}
and
\begin{align}
|\Psi_s(z)|&\le\pi(z_s-z)\sqrt{1+z_s^2},\label{eq:Psi-value-bound}\\[6pt]
|\Psi_s'(z)|&\le\pi\sqrt{1+z_s^2}.\label{eq:Psi-derivative-bound}
\end{align}
More precisely, $|\Psi_s(z)|\le-\psi_s(z)$ and
$|\Psi_s'(z)|\le\psi_s'(z)$ on this interval, where
\begin{equation*}
	\psi_s(z)=\sqrt{1+z_s^2}\sqrt{1+z^2}
	(\arctan z-\arctan z_s).
\end{equation*}
\end{proposition}

\revision{We now use the results of Proposition~\ref*{phi-psi} to derive estimates for each component of the reaction matrix.}

\subsubsection{Estimate of \texorpdfstring{$\textcolor{black}{\widehat{R}_1}$}{R1}}

Let $\ell(z)=z/(1+z^2)$ and set $\revision{T_1}=(D_z+\ell)W_1$.
The Darboux factorizations are
\[
(D_z-\ell)(D_z+\ell)=D_z^2+\ell'-\ell^2,
\qquad
(D_z+\ell)(D_z-\ell)=D_z^2-\ell'-\ell^2,
\]
where
\[
\ell'-\ell^2=\frac{1-2z^2}{(1+z^2)^2},\qquad
-\ell'-\ell^2=-\frac1{(1+z^2)^2}.
\]
They show that $\revision{T_1}$ satisfies the partner scalar equation
\eqref{eq:scalar-equation-1}. From~\eqref{eq:W1-data},
$\revision{T_1}(z_s)=0$ and $\revision{T_1}'(z_s)=-a^2$. Hence $\revision{T_1}=-a^2\Psi_s$.
Since $\revision{T_1}'=\ell \revision{T_1}-a^2W_1$ and $a>0$ for the present frequencies,
\begin{equation}\label{eq:W1-Psi}
W_1=\Psi_s'-\ell\Psi_s.
\end{equation}
Consequently, by Proposition~\ref{phi-psi},
\begin{align*}
|\textcolor{black}{\widehat{R}_1}(t,s)|
&\le\sqrt{\frac{1+z_t^2}{1+z_s^2}}
 \left(|\Psi_s'(z_t)|+|\ell(z_t)|\,|\Psi_s(z_t)|\right)\\[6pt]
&\le\pi\sqrt{1+z_t^2}
 \left(1+|\ell(z_t)|\frac{t-s}{\nu}\right).
\end{align*}
Since $\sqrt{1+z_t^2}=\sqrt{p_t}/|\xi|$ and
$\sqrt{1+z_t^2}|\ell(z_t)|\le1$, we obtain
\begin{equation}\label{eq:R1-bound}
|\textcolor{black}{\widehat{R}_1}(t,s)|\le\pi\left(\frac{\sqrt{p_t}}{|\xi|}+\frac{t-s}{\nu}\right).
\end{equation}

\subsubsection{Estimate of \texorpdfstring{$\textcolor{black}{\widehat{R}_2}$}{R2}}

By linearity of~\eqref{eq:W2} and~\eqref{eq:W2-data},
$W_2=-\ii\beta\xi\Psi_s$. Therefore
\begin{equation}\label{eq:R2-representation}
\textcolor{black}{\widehat{R}_2}(t,s)=-\ii\beta\xi\sqrt{\frac{1+z_t^2}{1+z_s^2}}\,\Psi_s(z_t).
\end{equation}
Proposition~\ref{phi-psi} implies
\begin{equation}\label{eq:R2-bound}
|\textcolor{black}{\widehat{R}_2}(t,s,\xi,\eta)|\le\pi|\beta|\frac{t-s}{\nu}\sqrt{p_t}.
\end{equation}

\subsubsection{Estimate of \texorpdfstring{$\textcolor{black}{\widehat{R}_4}$}{R4}}

The initial data~\eqref{eq:W4-data} give
\begin{equation}\label{eq:W4-representation}
W_4(z)=\Phi_s(z)+\frac{z_s}{1+z_s^2}\Psi_s(z).
\end{equation}
Proposition~\ref{phi-psi} yield, with $h=t-s$,
\begin{equation}\label{eq:R4-refined}
|\textcolor{black}{\widehat{R}_4}(t,s)|\le\sqrt{\frac{p_t}{p_s}}
 +\frac h\nu\frac{(|\xi|+2\pi|\eta_s|)\sqrt{p_t}}{p_s}.
\end{equation}
Since $|\xi|+2\pi|\eta_s|\le(1+2\pi)\sqrt{p_s}$,
\begin{equation}\label{eq:R4-bound}
|\textcolor{black}{\widehat{R}_4}(t,s)|\le C\left(1+\frac{t-s}{\nu}\right)\sqrt{\frac{p_t}{p_s}}.
\end{equation}

\subsubsection{Estimate of \texorpdfstring{$\textcolor{black}{\widehat{R}_3}$}{R3}}

Define $T_3=(D_z+\ell)W_3$. The same Darboux calculation gives
\[
T_3''+\left(a^2-\frac1{(1+z^2)^2}\right)T_3=0,
\]
with
\[
T_3(z_s)=-\ii\beta\xi,\qquad
T_3'(z_s)=-\ii\beta\xi\frac{z_s}{1+z_s^2}.
\]
By uniqueness, $T_3=-\ii\beta\xi W_4$. Thus
$W_3'+\ell W_3=-\ii\beta\xi W_4$, and the integrating factor
in~\eqref{eq:rho} gives
\[
\frac d{dz}(\rho W_3)=-\ii\beta\xi\rho W_4.
\]
Since $W_3(z_s)=0$, we obtain the exact representation
\begin{equation}\label{eq:R3-representation}
\textcolor{black}{\widehat{R}_3}(t,s)=\ii\beta\xi\int_{z_t}^{z_s}\rho(u;z_s)W_4(u)\,du.
\end{equation}

We now give the interval estimate required to bound this integral uniformly
in the base point $z_s$. Write $q(u)=1+u^2$, $q_s=1+z_s^2$, and
$\delta(u)=\arctan z_s-\arctan u$. Proposition~\ref{phi-psi} imply
\begin{align*}
|W_4(u)|
&\le\varphi_s(u)+\frac{|z_s|}{q_s}[-\psi_s(u)]\\[6pt]
&=\sqrt{\frac{q(u)}{q_s}}
  \bigl[1+(z_s+|z_s|)\delta(u)\bigr].
\end{align*}
For $z_s\le0$ the bracket is one. For $z_s>0$ use
$0\le\delta(u)\le\pi$. Thus, with $C_0=1+2\pi$,
\begin{equation}\label{eq:W4-interval}
|W_4(u)|\le C_0\sqrt{1+u^2},\qquad
|\rho(u;z_s)W_4(u)|\le\frac{C_0(1+u^2)}{\sqrt{1+z_s^2}},
\quad u\le z_s.
\end{equation}
These constants are independent of $a$ and $z_s$.
\revision{Since $z_s-z_t=(t-s)/\nu$, exact integration gives}
\[
\int_{z_t}^{z_s}(1+u^2)\,du
=\revision{\frac{t-s}{\nu}}\left(1+\frac{z_s^2+z_sz_t+z_t^2}{3}\right).
\]
Using $\eta_s=\xi z_s$, $\eta_t=\xi z_t$ in
\eqref{eq:R3-representation}, we obtain
\begin{equation}\label{eq:R3-average-bound}
|\textcolor{black}{\widehat{R}_3}(t,s)|\le C_0|\beta|\revision{\frac{t-s}{\nu}}
\frac{\xi^2+(\eta_s^2+\eta_s\eta_t+\eta_t^2)/3}{\sqrt{p_s}}.
\end{equation}
\revision{Using $\eta_s\eta_t\le(\eta_s^2+\eta_t^2)/2$ in (\ref*{eq:R3-average-bound}), we obtain}
\begin{equation}\label{eq:R3-bound}
|\textcolor{black}{\widehat{R}_3}(t,s)|\le C|\beta|\frac{t-s}{\nu}
 \frac{\xi^2+\eta_s^2+\eta_t^2}{\sqrt{p_s}}.
\end{equation}

\revision{Thus, the following proposition holds.}

\begin{proposition}[Two-parameter component bounds]\label{prop:components}
For $0\le s\le t$, $\xi\ne0$, and a fixed label $(\xi,\eta)$,
\begin{align}
|\textcolor{black}{\widehat{R}_1}(t,s)|&\le\pi\left(\frac{\sqrt{p_t}}{|\xi|}+\frac{t-s}{\nu}\right),
\label{eq:prop-R1}\\[5pt]
|\textcolor{black}{\widehat{R}_2}(t,s)|&\le\pi|\beta|\frac{t-s}{\nu}\sqrt{p_t},
\label{eq:prop-R2}\\[5pt]
|\textcolor{black}{\widehat{R}_3}(t,s)|&\le C|\beta|\frac{t-s}{\nu}
 \frac{\xi^2+\eta_s^2+\eta_t^2}{\sqrt{p_s}},
\label{eq:prop-R3}\\[5pt]
|\textcolor{black}{\widehat{R}_4}(t,s)|&\le C\left(1+\frac{t-s}{\nu}\right)\sqrt{\frac{p_t}{p_s}}.
\label{eq:prop-R4}
\end{align}
The constants $C$ are absolute. At $\xi=0$ the reaction matrix is $\Id$
under the origin convention fixed above.
\end{proposition}

\begin{proof}
The assertions are~\eqref{eq:R1-bound}, \eqref{eq:R2-bound},
~\eqref{eq:R4-bound} and \eqref{eq:R3-bound} .
\end{proof}
\revision{The following proposition refines Proposition~\ref*{prop:components}.}
\begin{proposition}[Refined component bounds]\label{lem:3.2}
	Under the above assumptions and component convention, one has
	\begin{align}
		\abs{\textcolor{black}{\widehat{R}_1}-1}
		&\le 2\pi\abs{\beta}^2\Gamma(t,s)/\nu,\label{eq:3.3}\\
		\abs{\textcolor{black}{\widehat{R}_4}-p_t/p_s}
		&\le (p_t/p_s)\,2\pi\abs{\beta}^2\Gamma(t,s)/\nu,\label{eq:3.4}\\
		\abs{\textcolor{black}{\widehat{R}_3}}
		&\le\frac{\abs{\beta\xi}}{\nu p_s}
		\bigl(\Gamma(t,s)+\pi\abs{\beta}^2\Gamma(t,s)^2/\nu\bigr),
		\label{eq:3.5}\\[4pt]
		\abs{\textcolor{black}{\widehat{R}_2}}
		&\le \pi\abs{\beta}\frac{h}{\nu}\sqrt{p_t}.
		\label{eq:3.5-R2}
	\end{align}
	Consequently, for $0<\nu\le1$ and fixed $\beta\ne0$,
	\begin{align}
		\abs{\Eh\textcolor{black}{\widehat{R}_1}}
		&\le C_\beta\nu^{-1}\Eh^{1/2},
		&\abs{\Eh\textcolor{black}{\widehat{R}_4}}
		&\le C_\beta\nu^{-1}(p_t/p_s)\Eh^{1/2},
		\label{eq:3.6}\\
		\abs{\Eh\textcolor{black}{\widehat{R}_3}}
		&\le C_\beta\nu^{-2}\abs{\xi}p_s^{-1}\Eh^{1/2},
		&\abs{\Eh\textcolor{black}{\widehat{R}_2}}
		&\le\pi\abs{\beta}\frac{h}{\nu}\sqrt{p_t}\,\Eh.
		\label{eq:3.7}
	\end{align}
	The constant $C_\beta$ depends only on $\beta$ and is independent of
	$\nu,s,t,\xi,\eta$.
\end{proposition}
\begin{proof}
\revision{Recalling the definitions $b=\beta\xi/\nu$ and $c(r)=-\dot p_r/p_r$, the reaction equation gives the component system}
	\begin{equation}\label{eq:component-system}
		\begin{cases}
			\partial_r\textcolor{black}{\widehat{R}_1}=\ii\revision{b}\textcolor{black}{\widehat{R}_2},\\
			\partial_r\textcolor{black}{\widehat{R}_3}=\ii\revision{b}\textcolor{black}{\widehat{R}_4},\\
			\partial_r\textcolor{black}{\widehat{R}_2}=\revision{\ii b\textcolor{black}{\widehat{R}_1}-c(r)\textcolor{black}{\widehat{R}_2}},\\
			\partial_r\textcolor{black}{\widehat{R}_4}=\revision{\ii b\textcolor{black}{\widehat{R}_3}-c(r)\textcolor{black}{\widehat{R}_4}},
		\end{cases}
		\qquad
		(\textcolor{black}{\widehat{R}_1},\textcolor{black}{\widehat{R}_2},\textcolor{black}{\widehat{R}_3},\textcolor{black}{\widehat{R}_4})(s,s)=(1,0,0,1).
	\end{equation}
	
	\medskip
	\noindent\textbf{Step 1. Estimates of $\textcolor{black}{\widehat{R}_2}$ and $\textcolor{black}{\widehat{R}_1}-1$.}
	Taking $r=t$ in the preceding component estimate \eqref{eq:prop-R2}
	gives \eqref{eq:3.5-R2}. To estimate $\textcolor{black}{\widehat{R}_1}-1$, integrate the first
	equation in \eqref{eq:component-system} and apply \eqref{eq:3.5-R2}
	on each subinterval $[s,r]$. This gives
	\begin{equation}\label{eq:R1-integral-estimate}
		\abs{\textcolor{black}{\widehat{R}_1}(t,s)-1}
		\le\frac{\pi\abs{\beta}^2\abs{\xi}}{\nu^2}
		\int_s^t(r-s)\sqrt{p_r}\dd r.
	\end{equation}
	By Cauchy--Schwarz,
	\begin{equation}\label{eq:time-cauchy}
		\int_s^t(r-s)\sqrt{p_r}\dd r
		\le\left(\int_s^t(r-s)^2\dd r\right)^{1/2}
		\left(\int_s^t p_r\dd r\right)^{1/2}
		=\frac{h^{3/2}}{\sqrt3}\Gamma(t,s)^{1/2}.
	\end{equation}
	Direct integration and completion of the square give
	\begin{equation}\label{eq:phase-square}
		\Gamma(t,s)=h\xi^2+h\left(\eta_s-\frac{h\xi}{2\nu}\right)^2
		+\frac{\xi^2h^3}{12\nu^2}
		\ge\frac{\xi^2h^3}{12\nu^2}.
	\end{equation}
	It follows that
	\[
	\frac{\abs{\xi}h^{3/2}}{\nu}\le\sqrt{12}\,\Gamma(t,s)^{1/2}.
	\]
	Combining this with \eqref{eq:R1-integral-estimate} and
	\eqref{eq:time-cauchy} proves \eqref{eq:3.3}.
	
	\medskip
	\noindent\textbf{Step 2. Estimate of $\textcolor{black}{\widehat{R}_4}-p_t/p_s$.}
	The determinant satisfies
	\[
	\partial_r\det\Rh(r,s)=\revision{-c(r)}\det\Rh(r,s),\qquad
	\det\Rh(s,s)=1.
	\]
	Indeed, this follows directly by differentiating
	$\textcolor{black}{\widehat{R}_1}\textcolor{black}{\widehat{R}_4}-\textcolor{black}{\widehat{R}_2}\textcolor{black}{\widehat{R}_3}$ using
	\eqref{eq:component-system}. Hence
	\begin{equation}\label{eq:determinant-inverse}
		\det\Rh(t,s)=\frac{p_t}{p_s}>0,\qquad
		\Rh(t,s)^{-1}=\frac{p_s}{p_t}
		\begin{pmatrix}\textcolor{black}{\widehat{R}_4}&-\textcolor{black}{\widehat{R}_3}\\-\textcolor{black}{\widehat{R}_2}&\textcolor{black}{\widehat{R}_1}\end{pmatrix}.
	\end{equation}
	
	Fix the target interval $[s,t]$ and introduce the reflected label
	\begin{equation}\label{eq:reflected-label}
		\widetilde\eta=\frac{(s+t)\xi}{\nu}-\eta.
	\end{equation}
	This label remains fixed as $u$ varies in $[s,t]$.
	The associated frequency path obeys
	\begin{equation}\label{eq:reflected-path}
		\widetilde\eta_u=\widetilde\eta-u\xi/\nu=-\eta_{s+t-u},\qquad
		\widetilde p_u=p_{s+t-u},\qquad
		\frac{\revision{\dot{\widetilde p}_u}}{\widetilde p_u}=\revision{c(s+t-u)}.
	\end{equation}
	In particular,
	\begin{equation}\label{eq:reflected-phase}
		\widetilde p_s=p_t,\qquad \widetilde p_t=p_s,\qquad
		\widetilde\Gamma(t,s)=\int_s^t\widetilde p_u\dd u=\Gamma(t,s).
	\end{equation}
	Let $\widetilde R(u,s)$ be the reaction matrix at the fixed label
	$(\xi,\widetilde\eta)$ and put $D=\operatorname{diag}(1,-1)$.
	Define
	\begin{equation}\label{eq:reflected-F}
		F(u)=D\Rh(s+t-u,s)\Rh(t,s)^{-1}D,\qquad s\le u\le t.
	\end{equation}
	Then $F(s)=\Id$, and differentiation gives
	\begin{align}
		F'(u)&=-D \revision{B_\nu}(s+t-u)D\,F(u)\notag\\
		&=\begin{pmatrix}
			0&\ii\revision{b}\\\ii\revision{b}&\revision{c(s+t-u)}
		\end{pmatrix}F(u).
		\label{eq:reflected-F-ode}
	\end{align}
	The coefficients are continuous because $p_u\ge\xi^2>0$.
	Uniqueness of the matrix initial-value problem therefore yields
	$F(u)=\widetilde R(u,s)$. Evaluating at $u=t$ and using
	\eqref{eq:determinant-inverse}, we obtain
	\begin{equation}\label{eq:reflected-matrix}
		\widetilde R(t,s)=D\Rh(t,s)^{-1}D
		=\frac{p_s}{p_t}
		\begin{pmatrix}\textcolor{black}{\widehat{R}_4}&\textcolor{black}{\widehat{R}_3}\\
			\textcolor{black}{\widehat{R}_2}&\textcolor{black}{\widehat{R}_1}\end{pmatrix}.
	\end{equation}
	Thus $\widetilde R_1(t,s)=(p_s/p_t)\textcolor{black}{\widehat{R}_4}(t,s)$.
	Applying the already established \eqref{eq:3.3} at the reflected label,
	and invoking \eqref{eq:reflected-phase}, gives
	\[
	\left|\frac{p_s}{p_t}\textcolor{black}{\widehat{R}_4}(t,s)-1\right|
	=\abs{\widetilde R_1(t,s)-1}
	\le\frac{2\pi\abs{\beta}^2}{\nu}\Gamma(t,s).
	\]
	Multiplication by $p_t/p_s$ proves \eqref{eq:3.4}.
	
	\medskip
	\noindent\textbf{Step 3. Estimate of $\textcolor{black}{\widehat{R}_3}$.}
	The second equation in \eqref{eq:component-system} and its zero initial
	value imply
	\begin{equation}\label{eq:R3-exact-integral}
		\textcolor{black}{\widehat{R}_3}(t,s)=\frac{\ii\beta\xi}{\nu}\int_s^t\textcolor{black}{\widehat{R}_4}(r,s)\dd r.
	\end{equation}
	For each $r\in[s,t]$, apply \eqref{eq:3.4} to the interval $[s,r]$:
	\begin{equation}\label{eq:R4-subinterval}
		\abs{\textcolor{black}{\widehat{R}_4}(r,s)}\le\frac{p_r}{p_s}
		\left(1+\frac{2\pi\abs{\beta}^2}{\nu}\Gamma(r,s)\right).
	\end{equation}
	Consequently,
	\begin{equation}\label{eq:R3-integral-bound}
		\abs{\textcolor{black}{\widehat{R}_3}(t,s)}\le\frac{\abs{\beta\xi}}{\nu p_s}
		\left[\Gamma(t,s)+\frac{2\pi\abs{\beta}^2}{\nu}
		\int_s^t p_r\Gamma(r,s)\dd r\right].
	\end{equation}
	Since $\partial_r\Gamma(r,s)=p_r$ and $\Gamma(s,s)=0$,
	\begin{equation}\label{eq:phase-chain-rule}
		\int_s^t p_r\Gamma(r,s)\dd r
		=\frac12\int_s^t\partial_r[\Gamma(r,s)^2]\dd r
		=\frac12\Gamma(t,s)^2.
	\end{equation}
	Substitution into \eqref{eq:R3-integral-bound} proves
	\eqref{eq:3.5}, including the coefficient $\pi$ in its quadratic term.
	
	\medskip
	\noindent\textbf{Step 4. Multiplication by the diffusion factor.}
	For $x\ge0$,
	\begin{equation}\label{eq:exponential-absorption}
		xe^{-x}\le\frac2e e^{-x/2},\qquad
		x^2e^{-x}\le\frac{16}{e^2}e^{-x/2}.
	\end{equation}
	These inequalities follow by maximizing $xe^{-x/2}$ and
	$x^2e^{-x/2}$, respectively. From \eqref{eq:3.3},
	\eqref{eq:exponential-absorption}, and $0<\nu\le1$,
	\begin{align*}
		\abs{\Eh\textcolor{black}{\widehat{R}_1}}
		&\le e^{-\Gamma(t,s)}+\frac{2\pi\abs{\beta}^2}{\nu}\Gamma(t,s) e^{-\Gamma(t,s)}\\
		&\le\left(1+\frac{4\pi\abs{\beta}^2}{e}\right)
		\nu^{-1}\Eh^{1/2}.
	\end{align*}
	The same argument applied to \eqref{eq:3.4} yields
	\[
	\abs{\Eh\textcolor{black}{\widehat{R}_4}}\le
	\left(1+\frac{4\pi\abs{\beta}^2}{e}\right)
	\nu^{-1}\frac{p_t}{p_s}\Eh^{1/2}.
	\]
	This proves \eqref{eq:3.6}. Next, \eqref{eq:3.5} gives
	\begin{align*}
		\abs{\Eh\textcolor{black}{\widehat{R}_3}}
		&\le\frac{\abs{\xi}}{p_s}
		\left[\frac{\abs{\beta}}{\nu}\Gamma(t,s) e^{-\Gamma(t,s)}
		+\frac{\pi\abs{\beta}^3}{\nu^2}\Gamma(t,s)^2e^{-\Gamma(t,s)}\right]\\
		&\le\frac{\abs{\xi}}{p_s}
		\left[\frac{2\abs{\beta}}{e\nu}
		+\frac{16\pi\abs{\beta}^3}{e^2\nu^2}\right]\Eh^{1/2}\\
		&\le\left(\frac{2\abs{\beta}}e+
		\frac{16\pi\abs{\beta}^3}{e^2}\right)
		\nu^{-2}\frac{\abs{\xi}}{p_s}\Eh^{1/2}.
	\end{align*}
	Multiplying \eqref{eq:3.5-R2} by $\Eh=e^{-\Gamma(t,s)}$ gives the second
	inequality in \eqref{eq:3.7}.
	A common permitted constant is
	\[
	C_\beta=1+\frac{4\pi\abs{\beta}^2}{e}
	+\frac{2\abs{\beta}}{e}
	+\frac{16\pi\abs{\beta}^3}{e^2}.
	\]
	All assertions also hold at $t=s$, directly from $\Rh(s,s)=\Id$.
\end{proof}
\section{Frequency-wise and Path-wise Estimates of $\Rh(t,s,\xi,\eta)$}
\label{sec:global}
\noindent
By estimating the Green's function from the perspectives of frequency
decomposition and path decomposition, we obtain the following lemmas.
\revision{We first state a lemma giving a global estimate for the reaction matrix.}

\begin{samepage}
\begin{lemma}[Global two-parameter estimate]\label{lem:3.1}
Let $\nu>0$ and $\beta\ne0$. There exists $C_\beta\ge1$, independent of
$s,t,\nu,\xi,\eta$, such that for $0\le s\le t$ and $\xi\ne0$,
\begin{align}
\|{\textcolor{black}{\widehat{\mathbf{R}}}(t,s)}\|&\le (1+\frac{t-s}{\nu})^2, \label{eq:3.1}\\[6pt]
\sqrt{\frac{p_s}{p_t}}\,\|\Rh(t,s,\xi,\eta)\|
&\le C_\beta\left(1+\frac{t-s}{\nu}\right), \label{eq:global-R}
\end{align}

where $\|M\|$ is defined as
\[
\|M\|:=
\left(\sum_{i,j}|M_{ij}|^2\right)^{1/2}
\le\sum_{i,j}|M_{ij}|.
\]

\end{lemma}
\end{samepage}

\revision{The proof of Lemma~\ref*{lem:3.1} relies on more refined estimates. In addition to the componentwise estimates established in Section~\ref*{sec:green}, we require estimates classified by the evolution path (see Lemma~\ref*{lem:monotone}) and by the frequency regime (see Lemmas~\ref*{lem:3.3} and~\ref*{lem:3.4}). This combination is the key technical ingredient in obtaining the improved transition threshold in this paper.}

\noindent\hspace*{2em}\revision{Recall that the reaction matrix satisfies}
\begin{equation}\label{eq:setting-ode}
 \begin{gathered}
 \partial_r\Rh(r,s)=\revision{B_\nu}(r)\Rh(r,s),\qquad \Rh(s,s)=\Id,
 \\[6pt]
 \revision{B_\nu}(r)=\begin{pmatrix}
  0&\ii\beta\xi/\nu\\
  \ii\beta\xi/\nu&\revision{\dot p_r/p_r}
 \end{pmatrix},\qquad
 \Rh=\begin{pmatrix}\textcolor{black}{\widehat{R}_1}&\textcolor{black}{\widehat{R}_3}\\\textcolor{black}{\widehat{R}_2}&\textcolor{black}{\widehat{R}_4}\end{pmatrix}.
 \end{gathered}
\end{equation}

\revision{We next establish estimates for the reaction matrix under one-sided path conditions.}

\begin{lemma}[One-sided energy bounds]\label{lem:monotone}
If $s\le t$ and $\xi\ne0$, then
\begin{align}
z_s\ge z_t\ge0&\quad\Longrightarrow\quad\|\Rh(t,s)\|\le1,
\label{eq:incoming}\\
0\ge z_s\ge z_t&\quad\Longrightarrow\quad\|\Rh(t,s)\|\le p_t/p_s.
\label{eq:outgoing}
\end{align}
For every interval, $\|\Rh(t,s)\|\le p_t/\revision{|\xi|}^2$.
\end{lemma}

\begin{proof}
For a solution $X=(X_1,X_2)^T$ of $\dot X=B_\nu X$, define
$\mathcal E_0=|X_1|^2+|X_2|^2$. Since $\beta\xi/\nu$ is real,
\begin{align*}
\mathcal E_0'
&=2\revision{\operatorname{Re}}\left[\frac{\ii\beta\xi}{\nu}
  (\overline{X_1}X_2+\overline{X_2}X_1)\right]
  +2\frac{\dot p_r}{p_r}|X_2|^2\\[6pt]
&=2\frac{\dot p_r}{p_r}|X_2|^2.
\end{align*}
On an incoming interval $z_r\ge0$, formula~\eqref{eq:p-derivative}
gives $\mathcal E_0'\le0$. On an outgoing interval $z_r\le0$,
\[
\mathcal E_0'\le2\frac{\dot p_r}{p_r}\mathcal E_0,
\qquad
\mathcal E_0(t)\le(p_t/p_s)^2\mathcal E_0(s).
\]
Taking square roots and the supremum over unit initial vectors proves
\eqref{eq:incoming}--\eqref{eq:outgoing}. If the interval crosses
$c=\nu\eta/\xi$, compose at $c$. The incoming factor has norm at most one,
and the outgoing factor has norm at most $p_t/p_c=p_t/\revision{|\xi|}^2$.
The same rough bound follows on one-sided intervals because $p_t/\revision{|\xi|}^2\ge1$
and $p_s\ge \revision{|\xi|}^2$.
\end{proof}

The following lemma gives the large-frequency
bound for the reaction matrix used together with this multiplier.

\begin{samepage}
\begin{lemma}[High-frequency symmetrizer]\label{lem:3.3}
Fix $K>\max\{1,2/|\beta|\}$. If $p_r\ge K^2$ for every $r\in[s,t]$
and $\xi\ne0$, then
\begin{equation}\label{eq:large-frequency}
\sqrt{p_s/p_t}\,\|\Rh(t,s)\|
\le\sqrt3\exp\left(\frac6{|\beta|K}\right)\le C_\beta.
\end{equation}
\end{lemma}
\end{samepage}

\begin{proof}
\revision{Recalling the definitions $b=\beta\xi/\nu$ and $c(r)=-\dot p_r/p_r$, set}
\[
\alpha_r=-\frac{\eta_r}{\beta p_r},\qquad
S_r=\begin{pmatrix}1&-\ii\alpha_r\\[6pt]
\ii\alpha_r&1\end{pmatrix}.
\]
Since $|\alpha_r|\le(|\beta|\sqrt{p_r})^{-1}
\le(|\beta|K)^{-1}<1/2$, we have
$\frac12\Id\le S_r\le\frac32\Id$.
Direct multiplication, using $\revision{2b\alpha_r=-c(r)}$, yields
\[
B_\nu(r)^*S_r+S_rB_\nu(r)
=\begin{pmatrix}
\revision{2b\alpha_r}&\revision{\ii c(r)\alpha_r}\\[6pt]
\revision{-\ii c(r)\alpha_r}&\revision{-2c(r)-2b\alpha_r}
\end{pmatrix}=\revision{-c(r)}S_r.
\]
For $\dot X=B_\nu X$, set $\mathcal H(r)=X(r)^*S_rX(r)/p_r$.
\revision{Using $-c(r)=\dot p_r/p_r$, cancellation gives}
\[
\mathcal H'(r)=X(r)^*\dot S_rX(r)/p_r
\le2|\dot\alpha_r|\mathcal H(r),
\qquad \|\dot S_r\|=|\dot\alpha_r|.
\]
It remains to control total variation; a pointwise bound on $\alpha_r$
alone would not suffice. As a function of $y=\eta_r$,
\[
\alpha_r=\Gamma(\eta_r),\qquad
\Gamma(y)=-\frac{y}{\beta(\revision{|\xi|}^2+y^2)},\qquad
\Gamma'(y)=\frac{y^2-\revision{|\xi|}^2}{\beta(\revision{|\xi|}^2+y^2)^2}.
\]
The function $\eta_r$ is strictly monotone, and $\Gamma'$ changes sign
only at $y=\pm \revision{|\xi|}$. Partition $[s,t]$ into at most three monotonicity
intervals of $\alpha_r$. On each interval the variation is at most
$2/(|\beta|K)$. Therefore
\[
\int_s^t|\dot\alpha_r|\,dr\le\frac6{|\beta|K},\qquad
\mathcal H(t)\le e^{12/(|\beta|K)}\mathcal H(s).
\]
Equivalence with the Euclidean energy yields
\[
\frac{|X(t)|^2}{p_t}
\le3e^{12/(|\beta|K)}\frac{|X(s)|^2}{p_s}.
\]
Take square roots and the supremum over unit initial vectors.
Since $K>1$, the last constant in~\eqref{eq:large-frequency} can be
chosen as $\sqrt3e^{6/|\beta|}$.
\end{proof}

\Needspace{8\baselineskip}
\revision{We next give estimates for the reaction matrix in the low-frequency regime.}

\begin{lemma}[Bounded-frequency estimate]\label{lem:3.4}
Fix $K>0$. If $\xi\ne0$ and $p_s,p_t\le K^2$, then
\begin{equation}\label{eq:bounded-frequency}
\sqrt{p_s/p_t}\,\|\Rh(t,s)\|\le C_{\beta,K}(1+L),
\qquad L=(t-s)/\nu.
\end{equation}
The constant is independent of $s,t,\nu,\xi,\eta$. No positive lower
bound on $K$ is needed.
\end{lemma}

\begin{proof}
First note the endpoint inequalities
\begin{equation}\label{eq:endpoint-inequalities}
\sqrt{p_s}\le\sqrt{p_t}+\revision{|\xi|}L\le(1+L)\sqrt{p_t},\qquad
\sqrt{p_t}\le\sqrt{p_s}+\revision{|\xi|}L\le(1+L)\sqrt{p_s}.
\end{equation}
\revision{These follow from $K_t-K_s=(0,-L\xi)$ and $\sqrt{p_s},\sqrt{p_t}\ge|\xi|$, where we define}
\[
\revision{K_r=(\xi,\eta_r)=\left(\xi,\eta-\frac{r\xi}{\nu}\right),\qquad r\in[s,t].}
\]
If $z_s\ge z_t\ge0$, combine~\eqref{eq:incoming} with the first inequality.
If $0\ge z_s\ge z_t$, combine~\eqref{eq:outgoing} with the second.
These cases include $z_s=0$ or $z_t=0$.

It remains to consider $z_s>0>z_t$. Put
$c=s+\nu z_s$, $u=|\eta_t|=-\revision{|\xi|}z_t$, and $v=|\eta_s|=\revision{|\xi|}z_s$.
Then
\begin{equation}\label{eq:crossing-relations}
u+v=\revision{|\xi|}L,\qquad \revision{|\xi|},u,\sqrt{p_s}\le K,\qquad
p_t=\revision{|\xi|}^2+u^2,\qquad \frac{\sqrt{p_s}}{\revision{|\xi|}}\le1+L.
\end{equation}
On $[c,t]$, the upper-right bound~\eqref{eq:prop-R3}, with $p_c=\revision{|\xi|}^2$
and $\eta_c=0$, gives
\begin{equation}\label{eq:outgoing-upper-right}
|\textcolor{black}{\widehat{R}_3}(t,c)|\le C|\beta|(u+u^3/\revision{|\xi|}^2).
\end{equation}
For the top-left entry we use a sharper estimate than~\eqref{eq:prop-R1}.
The first-row equation is $\textcolor{black}{\widehat{R}_1}=\ii\beta\xi \textcolor{black}{\widehat{R}_2}/\nu$.
Using~\eqref{eq:prop-R2} with source $c$, and writing
$\lambda=(t-c)/\nu=u/\revision{|\xi|}$, we obtain
\begin{align}
|\textcolor{black}{\widehat{R}_1}(t,c)-1|
&\le\pi|\beta|^2\revision{|\xi|}^2\int_0^\lambda w\sqrt{1+w^2}\,dw\notag\\[6pt]
&\le\pi|\beta|^2\revision{|\xi|}^2(\lambda^2/2+\lambda^3/3)
 \le C_\beta(u^2+u^3/\revision{|\xi|}).
\label{eq:outgoing-top-left}
\end{align}
By Lemma~\ref{lem:3.2}, the incoming factor satisfies
\[
|\textcolor{black}{\widehat{R}_1}(c,s)|,|\textcolor{black}{\widehat{R}_3}(c,s)|\le1,\qquad
|\textcolor{black}{\widehat{R}_2}(c,s)|\le C_\beta \revision{|\xi|},\qquad
|\textcolor{black}{\widehat{R}_4}(c,s)|\le \revision{|\xi|}^2/p_s+C_\beta \revision{|\xi|}.
\]
Composition in the convention~\eqref{eq:matrix-convention} reads
\begin{align*}
\textcolor{black}{\widehat{R}_1}(t,s)&=\textcolor{black}{\widehat{R}_1}(t,c)\textcolor{black}{\widehat{R}_1}(c,s)+\textcolor{black}{\widehat{R}_3}(t,c)\textcolor{black}{\widehat{R}_2}(c,s),\\[6pt]
\textcolor{black}{\widehat{R}_3}(t,s)&=\textcolor{black}{\widehat{R}_1}(t,c)\textcolor{black}{\widehat{R}_3}(c,s)+\textcolor{black}{\widehat{R}_3}(t,c)\textcolor{black}{\widehat{R}_4}(c,s).
\end{align*}
Consequently,
	\begin{align}\label{eq:3.11}
|\textcolor{black}{\widehat{R}_1}(t,s)|+|\textcolor{black}{\widehat{R}_3}(t,s)|\le C_\beta T,\qquad
T=1+u^2+u\revision{|\xi|}+u^3/\revision{|\xi|}+u\revision{|\xi|}^2/p_s+u^3/p_s,\\\notag
|\textcolor{black}{\widehat{R}_2}(t,s)|+|\textcolor{black}{\widehat{R}_4}(t,s)|\le C_\beta B,\qquad
B= \sqrt{p_t}\,(1+u/k)+\sqrt{p_t}\,(k+u)/p_s. 
\end{align}
To check every term, put $\varpi=\sqrt{p_s/p_t}$.
Since $u\le\sqrt{p_t}$ and~\eqref{eq:crossing-relations} holds,
\begin{align*}
\varpi&\le1+L,&
\varpi u^2&\le\sqrt{p_s}\,u\le K^2,\\[6pt]
\varpi u\revision{|\xi|}&\le\sqrt{p_s}\,\revision{|\xi|}\le K^2,&
\varpi u^3/\revision{|\xi|}&\le u^2\sqrt{p_s}/\revision{|\xi|}\le K^2(1+L),\\[6pt]
\varpi u\revision{|\xi|}^2/p_s&=\frac{u\revision{|\xi|}^2}{\sqrt{p_s}\sqrt{p_t}}\le \revision{|\xi|}\le K,&
\varpi u^3/p_s&=\frac{u^3}{\sqrt{p_s}\sqrt{p_t}}
 \le u^2/\revision{|\xi|}\le KL.
\end{align*}
For the second row, the component estimates~\eqref{eq:prop-R2} and
\eqref{eq:prop-R4} give
\[
\varpi|\textcolor{black}{\widehat{R}_2}|\le\pi|\beta|L\sqrt{p_s}\le\pi|\beta|KL,
\qquad \varpi|\textcolor{black}{\widehat{R}_4}|\le C(1+L).
\]

\end{proof}

\Needspace{5\baselineskip}
\begin{proof}[\revision{\textnormal{\textbf{Proof of Lemma~\ref*{lem:3.1}}}}]
\revision{To prove (\ref*{eq:3.1}), fix $(\xi,\eta)$ with $\xi\ne0$ and set $L=(t-s)/\nu$. Recall that $p_r=|K_r|^2$.}
For any $Y_s\in\mathbb C^2$, let $Y(r)=\Rh(r,s)Y_s$.
Then $Y(s)=Y_s$ and
\[
\frac{dY}{dr}
=
\begin{pmatrix}
0 & \revision{\ii\beta\xi/\nu}\\
\revision{\ii\beta\xi/\nu} & \revision{\dot p_r/p_r}
\end{pmatrix}Y.
\]
Since $\revision{\beta\xi/\nu}$ is real, the off-diagonal terms cancel in
the energy identity. Hence
\[
\frac{d}{dr}|Y(r)|^2
=2\frac{\revision{\dot p_r}}{p_r}|Y_2(r)|^2
\le 2\left(\frac{\revision{\dot p_r}}{p_r}\right)_+ |Y(r)|^2,
\]
where $a_+=\max\{a,0\}$.

Let $r_*\in[s,t]$ be a minimizer of $p_r$ on $[s,t]$.
Since $p_r$ is a convex quadratic in $r$, it is nonincreasing
on $[s,r_*]$ and nondecreasing on $[r_*,t]$. Therefore,
\[
\int_s^t\left(\frac{\revision{\dot p_r}}{p_r}\right)_+\,dr
=\int_{r_*}^t\frac{\revision{\dot p_r}}{p_r}\,dr
=\log\frac{p_t}{p_{r_*}}.
\]
By Gronwall's inequality,
\[
|Y(t)|^2\le
\left(\frac{p_t}{p_{r_*}}\right)^2|Y_s|^2.
\]
Taking square roots and then the supremum over $|Y_s|=1$ gives
\[
\revision{\lVert\Rh(t,s)\rVert}
\le \frac{p_t}{p_{r_*}}.
\]

Finally, by the triangle inequality and $\sqrt{p_{r_*}}\ge|\xi|$,
\[
\sqrt{p_t}
\le \sqrt{p_{r_*}}+|K_t-K_{r_*}|
=\sqrt{p_{r_*}}+\frac{t-r_*}{\nu}|\xi|
\le (1+L)\sqrt{p_{r_*}}.
\]
Consequently,
\[
\lVert\Rh(t,s)\rVert
\le \frac{p_t}{p_{r_*}}
\le (1+L)^2.
\]
For $\xi=0$, the coefficient matrix vanishes and
$\Rh(t,s)=I_2$, so the estimate holds in this case as well.

In the following, we want to prove the (\ref{eq:global-R}).
Fix once and for all $K=2+2/|\beta|$, and let $c=\nu\eta/\xi$.
Then
\[
p_r=\revision{|\xi|}^2+\frac{\revision{|\xi|}^2}{\nu^2}(r-c)^2.
\]
If $\revision{|\xi|}\ge K$, Lemma~\ref{lem:3.1} applies on the entire interval.
If $0<\revision{|\xi|}<K$, let
\[
c_-=c-\frac{\nu}{\revision{|\xi|}}\sqrt{K^2-\revision{|\xi|}^2},\qquad
c_+=c+\frac{\nu}{\revision{|\xi|}}\sqrt{K^2-\revision{|\xi|}^2}.
\]
The set $\{r:p_r\le K^2\}$ is exactly $[c_-,c_+]$.
Partition $[s,t]$ at those of $c_-,c_+$ lying in its interior.
There are at most two exterior pieces and at most one bounded-frequency
piece.

For example, if $s<c_-<c_+<t$, the normalized product is
\begin{align*}
\sqrt{\frac{p_s}{p_t}}\Rh(t,s)
={}&\left[\sqrt{\frac{p_{c_+}}{p_t}}\Rh(t,c_+)\right]
\left[\sqrt{\frac{p_{c_-}}{p_{c_+}}}\Rh(c_+,c_-)\right]\\[6pt]
&\hspace{25mm}\times
\left[\sqrt{\frac{p_s}{p_{c_-}}}\Rh(c_-,s)\right].
\end{align*}
The scalar weights telescope exactly. Taking norms gives at most
\[
C_\beta^2C_{\beta,K}\left(1+\frac{c_+-c_-}{\nu}\right)
\le C'_\beta(1+L).
\]
\end{proof}


\section{Proof of the Main Theorem}\label{sec:main-proof}
In the previous section, we have obtained estimates for $\Rh$ and $\Gh$. These estimates apply to the nonlinear part, and different expressions are needed for the linear part.

\subsection{Estimates for the Linear Part}
We first establish an estimate for $\Rh$ that will be used in the
subsequent proof of the linear estimates.

\begin{lemma}\label{lem:4.2}
The following estimate holds for $\Rh$:
\begin{equation}\label{eq:4.14}
\norm{\Rh(t,s)}\le C_\beta\bigl(1+\xi^{-2}\bigr)
\bigl(1+\sqrt{p_t}\bigr).
\end{equation}
\end{lemma}

\begin{proof}
Let $K>\max\{1,\,2/\abs{\beta}\}$ be the fixed constant in Lemma
\ref{lem:3.3}. We distinguish two cases.

\emph{(i) If $p_t\le K^2$}, Lemma \ref{lem:3.1} gives
\[
\norm{\Rh(t,s)}\le\frac{p_t}{\xi^2}\le\frac{K^2}{\xi^2}
\le C_\beta(1+\xi^{-2})(1+\sqrt{p_t}).
\]

\emph{(ii) If $p_t>K^2$}, we distinguish the following two subcases.

If $p_r\ge K^2$ for all $r\in[s,t]$, Lemma \ref{lem:3.3} yields
\[
\sqrt{\frac{p_s}{p_t}}\,\norm{\Rh(t,s)}\le C_\beta.
\]
Hence
\[
\norm{\Rh(t,s)}\le C_\beta\sqrt{\frac{p_t}{p_s}}
\le\frac{C_\beta}{K}\sqrt{p_t}
\le C_\beta(1+\xi^{-2})(1+\sqrt{p_t}).
\]

If $\min_{r\in[s,t]}p_r<K^2$, let
\[
r_*:=\max\{r\in[s,t]:p_r=K^2\}.
\]
By the continuity of $p_r$ and the inequality $p_t>K^2$,
\[
s<r_*<t,\qquad p_{r_*}=K^2,\qquad p_r\ge K^2\quad(r_*\le r\le t).
\]
Lemmas \ref{lem:3.3} and Lemma \ref{lem:3.1} give, respectively,
\[
\norm{\Rh(t,r_*)}\le C_\beta\sqrt{\frac{p_t}{p_{r_*}}}
=\frac{C_\beta}{K}\sqrt{p_t},
\qquad
\norm{\Rh(r_*,s)}\le\frac{p_{r_*}}{\xi^2}=\frac{K^2}{\xi^2}.
\]
Combining these bounds with
$\Rh(t,s)=\Rh(t,r_*)\Rh(r_*,s)$, we obtain
\begin{align*}
\norm{\Rh(t,s)}
&\le\norm{\Rh(t,r_*)}\,\norm{\Rh(r_*,s)}\\[6pt]
&\le\frac{C_\beta}{K}\sqrt{p_t}\,\frac{K^2}{\xi^2}
=C_\beta K\xi^{-2}\sqrt{p_t}\\[6pt]
&\le C_\beta(1+\xi^{-2})(1+\sqrt{p_t}).
\end{align*}
This proves \eqref{eq:4.14} in all cases.
\end{proof}

\revision{ For convenience, we define}
\[
\revision{V=(v,b)^{\mathsf T},\qquad V^\sharp=(v^\sharp,b^\sharp)^{\mathsf T}.}
\]
\revision{For $U^\sharp=(\omega^\sharp,j^\sharp)^{\mathsf T},$ by Duhamel's principle, the solution of (\ref*{eq:sheared-system}) satisfies}
\begin{equation}\label{eq:duhamel-sharp}
\revision{U^\sharp(t)=\revision{\mathbf{G}}(t,0)\revision{*} U_0^\sharp
+\frac1\nu\int_0^t\revision{\revision{\mathbf{G}}(t,s)\revision{*}\mathcal N^\sharp(V,V)(s)}\dd s,}
\end{equation}
\revision{where}
\begin{equation}\label{eq:nonlinearity-sharp}
\revision{\mathcal N^\sharp(V,V):=\mathcal N^\sharp
=\begin{pmatrix}
-\nabla_t^\perp\cdot\Div_t(v^\sharp\otimes v^\sharp-b^\sharp\otimes b^\sharp)\\[6pt]
-\nabla_t^\perp\cdot\Div_t(b^\sharp\otimes v^\sharp-v^\sharp\otimes b^\sharp)
\end{pmatrix}, \ \ \ \ U_0^\sharp=U_0.}
\end{equation}
\revision{For a two-component function $f=f(Z)$, the convolution in shear coordinates is defined by}
\[
\revision{(\revision{\mathbf{G}}(t,s)\revision{*} f)(Z)
:=\int_{\R^2}\revision{\mathbf{G}}(t,s;Z-Z')f(Z')\,dZ',\qquad Z=(X,Y).}
\]

For $V \in C([0,T];H^1(\R^2))$ and finite $T$, define
\begin{equation}\label{eq:4.15}
\XV_V(T)=\sup_{0\le t\le T}
\bigl[\w(t)^{1/2}A_V(t)+\sqrt{(t+\theta)(1+t)}\,B_V(t)\bigr],
\end{equation}
where
\[
\revision{\begin{aligned}
A_V(t)&=\norm{V(t)}_{L^2},\\[4pt]
B_V(t)&=\norm{\nabla V(t)}_{L^2}=\norm{U(t)}_{L^2},
\end{aligned}}\qquad
\w(t)=1+\frac{t}{\theta},\quad \theta=\nu^{2/3}.
\]
\revision{The shear map has Jacobian one, so $\norm{V^\sharp(t)}_{L^p}=\norm{V(t)}_{L^p}$ and $\norm{\nabla_tV^\sharp(t)}_{L^2}=\norm{\nabla V(t)}_{L^2}$.} We first estimate the linear part.

\begin{lemma}\label{lem:4.3}
Let $\revision{U_L^\sharp}=\revision{\mathbf{G}}(t,0)\revision{*}\revision{U_0^\sharp}$ and recover
$\revision{V_L^\sharp}=\revision{\nabla_t^\perp\Delta_t^{-1}}\revision{U_L^\sharp}$ by the Biot--Savart law. Then
\begin{align}
A_{V_L}(t) &\le C_\beta\mathcal{I}\,\w(t)^{-3/2}, \label{eq:4.16}\\[6pt]
B_{V_L}(t) &\le C_\beta\nu^{-1/3}\mathcal{I}\,\w(t)^{-3}. \label{eq:4.17}
\end{align}
In particular, there exists $C_L\ge 1$ such that
\begin{equation}\label{eq:4.18}
\XV_{V_L}(T)\le C_L\mathcal{I}.
\end{equation}
The constants are independent of $T,\nu$.
\end{lemma}

\begin{proof}
Let
\[
r=\frac{t}{\theta},\qquad
m(\xi,\eta)=\langle(\xi,\eta)\rangle^2(1+\xi^{-2})^2,\qquad
\norm{m\revision{\widehat{U_0^\sharp}}}_{L^2}=\mathcal{I}.
\]
By \eqref{eq:4.19} and $\theta=\nu^{2/3}$,
\[
\Gamma(t,0)\ge\frac{t^3\xi^2}{12\nu^2}=\frac{\xi^2r^3}{12},\qquad
\sqrt{p_t}\le\sqrt{p_0}+\frac{t\abs{\xi}}{\nu}
=\sqrt{p_0}+\nu^{-1/3}r\abs{\xi},\qquad
\w(t)=1+r.
\]

We first prove \eqref{eq:4.16}. By \eqref{eq:4.14} and $p_t\ge\xi^2$,
\begin{align*}
m^{-1}p_t^{-1/2}\norm{\revision{\widehat{\mathbf{G}}}(t,0)}
&\le C_\beta\frac{\xi^2}{(1+\xi^2)\langle(\xi,\eta)\rangle^2}
\bigl(1+p_t^{-1/2}\bigr)\textcolor{black}{\widehat{\mathbf{E}}}(t,0)\\[6pt]
&\le C_\beta\frac{\xi^2}{1+\xi^2}(1+\abs{\xi}^{-1})
e^{-\xi^2r^3/12}\\
&\le C_\beta\min\{\abs{\xi},1\}\,e^{-\xi^2r^3/12}.
\end{align*}
\[
\sup_\xi\min\{\abs{\xi},1\}\,e^{-\xi^2r^3/12}
\le
\begin{cases}
1 & 0\le r<1\\[6pt]
r^{-3/2}\displaystyle\sup_{u\ge 0}u\,e^{-u^2/12} & r\ge 1
\end{cases}
\le C(1+r)^{-3/2}.
\]
By Plancherel's identity,
\begin{align*}
A_{V_L}(t)
&\le C\norm{p_t^{-1/2}\revision{\widehat{\mathbf{G}}}(t,0)\revision{\widehat{U_0^\sharp}}}_{L^2}\\[6pt]
&\le C\norm{m^{-1}p_t^{-1/2}\revision{\widehat{\mathbf{G}}}(t,0)}_{\revision{L^\infty}}\,
\norm{m\revision{\widehat{U_0^\sharp}}}_{L^2}
\le C_\beta\mathcal{I}\,\w(t)^{-3/2}.
\end{align*}

Next, we prove \eqref{eq:4.17}. By \eqref{eq:4.14},
\[
m^{-1}\norm{\revision{\widehat{\mathbf{G}}}(t,0)}
\le C_\beta\frac{\xi^2}{1+\xi^2}
\left[\frac{1+\sqrt{p_0}}{\langle(\xi,\eta)\rangle^2}
+\frac{\nu^{-1/3}r\abs{\xi}}{\langle(\xi,\eta)\rangle^2}\right]
e^{-\xi^2r^3/12}.
\]

If $0\le r<1$,
\[
\frac{1+\sqrt{p_0}}{\langle(\xi,\eta)\rangle^2}\le 2,\qquad
\frac{\abs{\xi}^3}{(1+\xi^2)\langle(\xi,\eta)\rangle^2}\le
\frac{\abs{\xi}^3}{(1+\xi^2)^2}\le 1,
\]
\[
\norm{m^{-1}\revision{\widehat{\mathbf{G}}}(t,0)}_{\revision{L^\infty}}
\le C_\beta(1+\nu^{-1/3}r)\le C_\beta\nu^{-1/3}.
\]

If $r\ge 1$, then for $a=2,3$,
\[
\sup_\xi\abs{\xi}^a e^{-\xi^2r^3/12}
=r^{-3a/2}\sup_{u\ge 0}u^a e^{-u^2/12}\le C_a r^{-3a/2},
\]
\[
\norm{m^{-1}\revision{\widehat{\mathbf{G}}}(t,0)}_{\revision{L^\infty}}
\le C_\beta\Bigl(r^{-3}+\nu^{-1/3}r\,r^{-9/2}\Bigr)
\le C_\beta\nu^{-1/3}r^{-3}.
\]

Therefore,
\[
\norm{m^{-1}\revision{\widehat{\mathbf{G}}}(t,0)}_{\revision{L^\infty}}
\le C_\beta\nu^{-1/3}(1+r)^{-3},
\]
\begin{align*}
B_{V_L}(t)
&\le C\norm{\revision{\widehat{\mathbf{G}}}(t,0)\revision{\widehat{U_0^\sharp}}}_{L^2} \le C\norm{m^{-1}\revision{\widehat{\mathbf{G}}}(t,0)}_{\revision{L^\infty}}\,
\norm{m\revision{\widehat{U_0^\sharp}}}_{L^2}\\
&\le C_\beta\nu^{-1/3}\mathcal{I}\,\w(t)^{-3}.
\end{align*}

Finally, we prove \eqref{eq:4.18}. Since $0<\theta\le 1$,
\[
1+t\le 1+t/\theta=\w(t),\qquad
t+\theta=\theta\w(t),\qquad
\theta^{1/2}=\nu^{1/3}.
\]
\[
\w(t)^{1/2}A_{V_L}(t)\le C_\beta\mathcal{I}\,\w(t)^{-1},
\]
\[
\sqrt{(t+\theta)(1+t)}\,B_{V_L}(t)
\le C_\beta\mathcal{I}\,\w(t)^{-5/2}(1+t)^{1/2}
\le C_\beta\mathcal{I}\,\w(t)^{-2}.
\]
Hence
\[
\XV_{V_L}(T)\le C_\beta\mathcal{I}\sup_{0\le t\le T}
\bigl[\w(t)^{-1}+\w(t)^{-2}\bigr]\le C_L\mathcal{I}.
\]
\end{proof}

\subsection{Fourier Structure for the Bilinear Part}
\revision{At the source time $s$, define}
\[
F_1=\revision{v^\sharp\otimes v^\sharp-b^\sharp\otimes b^\sharp},\qquad
F_2=\revision{b^\sharp\otimes v^\sharp-v^\sharp\otimes b^\sharp}.
\]
\revision{From the definition of $\mathcal N^\sharp(V,V)$ in (\ref*{eq:nonlinearity-sharp}), for $\ell=1,2$,}
\[
\widehat{-\revision{\nabla_s^\perp\cdot\Div_s} F_\ell}
=-\xi\eta_s\widehat{F_\ell^{11}}-\eta_s^2\widehat{F_\ell^{12}}
+\xi^2\widehat{F_\ell^{21}}+\xi\eta_s\widehat{F_\ell^{22}}.
\]
Clearly,
\[
\xi^2\eta_s^2+\eta_s^4+\xi^4+\xi^2\eta_s^2=p_s^2.
\]
\revision{By the Cauchy--Schwarz inequality,}
\[
\revision{\begin{aligned}
\left|\widehat{-\nabla_s^\perp\cdot\Div_s F_\ell}\right|
&\le \left(\xi^2\eta_s^2+\eta_s^4+\xi^4+\xi^2\eta_s^2\right)^{1/2}
\left(\sum_{i,j=1}^2\left|\widehat{F_\ell^{ij}}\right|^2\right)^{1/2}\\[4pt]
&=p_s\left|\widehat{F_\ell}\right|.
\end{aligned}}
\]
\revision{Moreover,}
\[
\revision{\left|\widehat{\nabla_s F_\ell}\right|^2
=\sum_{i,j=1}^2\left(\xi^2+\eta_s^2\right)\left|\widehat{F_\ell^{ij}}\right|^2
=p_s\left|\widehat{F_\ell}\right|^2,}
\]
\revision{and hence}
\[
\revision{\left|\widehat{-\nabla_s^\perp\cdot\Div_s F_\ell}\right|
\le p_s\left|\widehat{F_\ell}\right|
=p_s^{1/2}\left|\widehat{\nabla_s F_\ell}\right|.}
\]

\subsection{Green's Function Estimates for the Bilinear Part}
\revision{Recall that}
\[
\Gamma(t,s)=\int_s^t p_r\,dr,\qquad
p_r=\xi^2+\eta_r^2,\qquad
\eta_r=\eta-\frac{r\xi}{\nu}.
\]
\revision{For $h=t-s>0$, set $D_h=1+h^2/(12\nu^2)$. Then}
\begin{equation}\label{eq:4.19}
\Gamma(t,s)=h\bigl[D_h\xi^2+(\eta_s-h\xi/(2\nu))^2\bigr],
\qquad
\Gamma(t,s)\ge\frac{h}{6}(p_s+p_t).
\end{equation}

\noindent\revision{Indeed,}
\[
\Gamma(t,s)=\int_s^t p_r\,dr
=\int_0^h\bigl[\xi^2+(\eta_s-u\xi/\nu)^2\bigr]\,du
=h\bigl[D_h\xi^2+(\eta_s-h\xi/(2\nu))^2\bigr].
\]
Also, $\eta_t=\eta_s-h\xi/\nu$, so
\[
\Gamma(t,s)=h\xi^2+\frac{h}{3}(\eta_s^2+\eta_s\eta_t+\eta_t^2),
\qquad
\Gamma(t,s)-\frac{h}{6}(p_s+p_t)=\frac{2h}{3}\xi^2+\frac{h}{6}
(\eta_s+\eta_t)^2\ge 0.
\]

We now give the Gaussian multiplier estimates for the shear-flow
heat kernel $\textcolor{black}{\widehat{\mathbf{E}}}(t,s)=e^{-\Gamma(t,s)}$ that are used in the
bilinear estimates below.

\begin{lemma}\label{lem:4.4}
For fixed ${\revision{\alpha}}>0$, $1\le r<\infty$, and $m\ge 0$, we have
\begin{align}
\norm{\textcolor{black}{\widehat{\mathbf{E}}^{\revision{\alpha}}}}_{L^r} &= C_{{\revision{\alpha}},r}\,h^{-1/r}D_h^{-1/(2r)},
\label{eq:4.20}\\[6pt]
\norm{p_s^{m/2}\textcolor{black}{\widehat{\mathbf{E}}^{\revision{\alpha}}}}_{L^r}
+\norm{p_t^{m/2}\textcolor{black}{\widehat{\mathbf{E}}^{\revision{\alpha}}}}_{L^r}
&\le C_{{\revision{\alpha}},r,m}\,h^{-m/2-1/r}D_h^{-1/(2r)}, \label{eq:4.21}\\[6pt]
\norm{p_s p_t^{-1/2}\textcolor{black}{\widehat{\mathbf{E}}^{\revision{\alpha}}}}_{L^2} &\le C_{\revision{\alpha}}\,h^{-1}.
\label{eq:4.22}
\end{align}
\end{lemma}

\begin{proof}
We first prove \eqref{eq:4.20}. Let
\[
y=\eta_s-\frac{h\xi}{2\nu},\qquad
u=\sqrt{hD_h}\,\xi,\qquad
v=\sqrt{h}\,y,\qquad
d\xi\,d\eta_s=h^{-1}D_h^{-1/2}\,du\,dv.
\]
Then
\begin{align*}
\norm{\textcolor{black}{\widehat{\mathbf{E}}^{\revision{\alpha}}}}_{L^r}^r
&=h^{-1}D_h^{-1/2}\int_{\R^2}e^{-{\revision{\alpha}}r(u^2+v^2)}\,du\,dv\\[6pt]
&=2\pi h^{-1}D_h^{-1/2}\int_0^\infty\rho\,e^{-{\revision{\alpha}}r\rho^2}\,d\rho
=\frac{\pi}{2}\,h^{-1}D_h^{-1/2}\cdot\frac{1}{{\revision{\alpha}}r},\\[6pt]
\norm{\textcolor{black}{\widehat{\mathbf{E}}^{\revision{\alpha}}}}_{L^r}
&=\Bigl(\frac{\pi}{{\revision{\alpha}}r}\Bigr)^{1/r}h^{-1/r}D_h^{-1/(2r)}.
\end{align*}

Next, we prove \eqref{eq:4.21}. By \eqref{eq:4.19}, for $a\in\{s,t\}$,
\[
p_a^{m/2}\textcolor{black}{\widehat{\mathbf{E}}^{{\revision{\alpha}}/2}}\le p_a^{m/2}e^{-{\revision{\alpha}}h\,p_a/12}
\le h^{-m/2}\sup_{q\ge 0}q^{m/2}e^{-{\revision{\alpha}}q/12}\le C_{{\revision{\alpha}},m}\,h^{-m/2},
\]
\[
\norm{p_a^{m/2}\textcolor{black}{\widehat{\mathbf{E}}^{\revision{\alpha}}}}_{L^r}
\le C_{{\revision{\alpha}},m}\,h^{-m/2}\norm{\textcolor{black}{\widehat{\mathbf{E}}^{\revision{\alpha}}}}_{L^r}
\le C_{{\revision{\alpha}},r,m}\,h^{-m/2-1/r}D_h^{-1/(2r)}.
\]

Finally, we prove \eqref{eq:4.22}. Let $\lambda=h/\nu$. Then
\[
\eta_t=\eta_s-\lambda\xi,\qquad
d\xi\,d\eta_s=d\xi\,d\eta_t,\qquad
\Gamma(t,s)=h\bigl[D_h\xi^2+(\eta_t+\lambda\xi/2)^2\bigr],
\]
\[
p_s=\xi^2+(\eta_t+\lambda\xi)^2\le 2p_t+2\lambda^2\xi^2,
\qquad
\frac{p_s^2}{p_t}\le 8p_t+8\lambda^4\frac{\xi^4}{p_t}.
\]
By \eqref{eq:4.21},
\[
\int_{\R^2}p_t\textcolor{black}{\widehat{\mathbf{E}}^{2{\revision{\alpha}}}}\,d\xi\,d\eta_s
=\norm{p_t^{1/2}\textcolor{black}{\widehat{\mathbf{E}}^{\revision{\alpha}}}}_{L^2}^2
\le C_{\revision{\alpha}}\,h^{-2}D_h^{-1/2}\le C_{\revision{\alpha}}\,h^{-2}.
\]
We also have
\[
\int_{\R}\frac{d\eta_t}{\xi^2+\eta_t^2}=\frac{\pi}{\abs{\xi}}
\quad(\xi\neq 0),\qquad
\int_{\R}\abs{\xi}^3e^{-A\xi^2}\,d\xi=A^{-2}\int_0^\infty
q\,e^{-q}\,dq=A^{-2},\quad A>0,
\]
\[
\frac{\lambda^4}{D_h^2}=\frac{\lambda^4}{(1+\lambda^2/12)^2}\le 144.
\]
Therefore,
\begin{align*}
\lambda^4\int_{\R^2}\frac{\xi^4}{p_t}\textcolor{black}{\widehat{\mathbf{E}}^{2{\revision{\alpha}}}}\,d\xi\,d\eta_s
&\le\lambda^4\int_{\R}\xi^4e^{-2{\revision{\alpha}}hD_h\xi^2}
\Bigl(\int_{\R}\frac{d\eta_t}{\xi^2+\eta_t^2}\Bigr)\,d\xi\\[6pt]
&=\pi\lambda^4\int_{\R}\abs{\xi}^3e^{-2{\revision{\alpha}}hD_h\xi^2}\,d\xi
=\frac{\pi\lambda^4}{4{\revision{\alpha}}^2h^2D_h^2}\le C_{\revision{\alpha}}\,h^{-2},
\end{align*}
\[
\norm{p_s p_t^{-1/2}\textcolor{black}{\widehat{\mathbf{E}}^{\revision{\alpha}}}}_{L^2}^2
\le 8\int_{\R^2}p_t\textcolor{black}{\widehat{\mathbf{E}}^{2{\revision{\alpha}}}}\,d\xi\,d\eta_s
+8\lambda^4\int_{\R^2}\frac{\xi^4}{p_t}\textcolor{black}{\widehat{\mathbf{E}}^{2{\revision{\alpha}}}}\,d\xi\,d\eta_s
\le C_{\revision{\alpha}}\,h^{-2}.
\]
Thus $\norm{p_s p_t^{-1/2}\textcolor{black}{\widehat{\mathbf{E}}^{\revision{\alpha}}}}_{L^2}\le C_{\revision{\alpha}}\,h^{-1}$.
\end{proof}
To establish the long-time estimates in Proposition \ref{prop:4.6}, we first derive bounds for Gaussian multipliers containing the horizontal frequency factor $|\xi|$.
\begin{lemma}\label{lem:4.5}
For fixed ${\revision{\alpha}}>0$, we have
\begin{align}
\norm{\abs{\xi}\textcolor{black}{\widehat{\mathbf{E}}^{\revision{\alpha}}}}_{L^2} &\le C_{\revision{\alpha}}\,h^{-1}D_h^{-3/4},
\label{eq:4.23}\\[6pt]
\norm{\abs{\xi}p_t^{-1/2}\textcolor{black}{\widehat{\mathbf{E}}^{\revision{\alpha}}}}_{L^2}
&\le C_{\revision{\alpha}}\,h^{-1/2}D_h^{-1/2}. \label{eq:4.24}
\end{align}
\end{lemma}

\begin{proof}
We first prove \eqref{eq:4.23}. Let
\[
z=\eta_s-\frac{h\xi}{2\nu},\qquad
\Gamma(t,s)=h(D_h\xi^2+z^2).
\]
By the one-dimensional Gaussian integral formula
\[
\int_{\R}e^{-ax^2}\,dx=\sqrt{\frac{\pi}{a}},\qquad
\int_{\R}x^2e^{-ax^2}\,dx=\frac{\sqrt{\pi}}{2a^{3/2}}
\qquad(a>0),
\]
we have
\begin{align*}
\norm{\abs{\xi}\textcolor{black}{\widehat{\mathbf{E}}^{\revision{\alpha}}}}_{L^2}^2
&=\int_{\R^2}\xi^2e^{-2{\revision{\alpha}}h(D_h\xi^2+z^2)}\,d\xi\,dz\\[6pt]
&=\Bigl(\int_{\R}\xi^2e^{-2{\revision{\alpha}}hD_h\xi^2}\,d\xi\Bigr)
\Bigl(\int_{\R}e^{-2{\revision{\alpha}}hz^2}\,dz\Bigr)\\[6pt]
&=\frac{\sqrt{\pi}}{2(2{\revision{\alpha}}hD_h)^{3/2}}\cdot
\frac{\sqrt{\pi}}{(2{\revision{\alpha}}h)^{1/2}}
=\frac{\pi}{8{\revision{\alpha}}^2}\,h^{-2}D_h^{-3/2}.
\end{align*}
Therefore,
\[
\norm{\abs{\xi}\textcolor{black}{\widehat{\mathbf{E}}^{\revision{\alpha}}}}_{L^2}
=\frac{\sqrt{\pi}}{2\sqrt{2}\,{\revision{\alpha}}}\,h^{-1}D_h^{-3/4}
\le C_{\revision{\alpha}}\,h^{-1}D_h^{-3/4}.
\]

Next, we prove \eqref{eq:4.24}. Let
\[
q=\eta_t=\eta_s-\frac{h\xi}{\nu},\qquad
p_t=\xi^2+q^2.
\]
By \eqref{eq:4.19},
\[
\Gamma(t,s)=h\left[D_h\xi^2+\Bigl(q+\frac{h\xi}{2\nu}\Bigr)^2\right]
\ge hD_h\xi^2.
\]
For $\xi\neq 0$,
\[
\int_{\R}\frac{dq}{\xi^2+q^2}=\frac{1}{\abs{\xi}}
\int_{\R}\frac{dz}{1+z^2}=\frac{\pi}{\abs{\xi}}.
\]
Thus, by Tonelli's theorem,
\begin{align*}
\norm{\abs{\xi}p_t^{-1/2}\textcolor{black}{\widehat{\mathbf{E}}^{\revision{\alpha}}}}_{L^2}^2
&=\int_{\R^2}\frac{\xi^2}{\xi^2+q^2}
\,e^{-2{\revision{\alpha}}h[D_h\xi^2+(q+h\xi/(2\nu))^2]}\,d\xi\,dq\\[6pt]
&\le\int_{\R}\xi^2e^{-2{\revision{\alpha}}hD_h\xi^2}
\Bigl(\int_{\R}\frac{dq}{\xi^2+q^2}\Bigr)\,d\xi\\[6pt]
&=\pi\int_{\R}\abs{\xi}\,e^{-2{\revision{\alpha}}hD_h\xi^2}\,d\xi
=2\pi\int_0^\infty\xi\,e^{-2{\revision{\alpha}}hD_h\xi^2}\,d\xi
=\frac{\pi}{2{\revision{\alpha}}hD_h}.
\end{align*}
Consequently,
\[
\norm{\abs{\xi}p_t^{-1/2}\textcolor{black}{\widehat{\mathbf{E}}^{\revision{\alpha}}}}_{L^2}
\le\sqrt{\frac{\pi}{2{\revision{\alpha}}}}\,h^{-1/2}D_h^{-1/2}
\le C_{\revision{\alpha}}\,h^{-1/2}D_h^{-1/2}.
\]
\end{proof}

\revision{Recall the definition of $\mathcal N^\sharp(V,V)$ in (\ref*{eq:nonlinearity-sharp}). We next establish several useful estimates for the integrand in the nonlinear Duhamel integral.}

\begin{proposition}\label{prop:4.6}
\revision{Let $V(s)=(v(s),b(s))^{\mathsf T}\in H^1(\R^2)$ satisfy $\nabla\cdot v=\nabla\cdot b=0$. Let $h=t-s>0$ and $L=h/\nu$. Then, we have}
\begin{align}
\norm{\revision{\mathbf{G}}(t,s)\revision{*}\revision{\mathcal N^\sharp}(V,V)}_{L^2}
&\le C(1+L)^2h^{-3/4}D_h^{-1/8}B_V\norm{\revision{V^\sharp}}_{L^4}, \label{eq:4.25}\\[6pt]
\norm{\revision{\nabla_t^\perp\Delta_t^{-1}}\revision{\bigl(\revision{\mathbf{G}}(t,s)\revision{*}\revision{\mathcal N^\sharp}(V,V)\bigr)}}_{L^2}
&\le C(1+L)^2h^{-3/4}D_h^{-1/8}\norm{\revision{V^\sharp}}_{L^4}A_V. \label{eq:4.26}
\end{align}
For $h\ge\nu$, the following estimates hold:
\begin{align}
\nu^{-1}\norm{\revision{\mathbf{G}}(t,s)\revision{*}\revision{\mathcal N^\sharp}(V,V)}_{L^2}
&\le C_\beta\nu^{-3/2}h^{-1}A_V^2, \label{eq:4.27}\\[6pt]
\nu^{-1}\norm{\revision{\nabla_t^\perp\Delta_t^{-1}}\revision{\bigl(\revision{\mathbf{G}}(t,s)\revision{*}\revision{\mathcal N^\sharp}(V,V)\bigr)}}_{L^2}
&\le C_\beta\nu^{-3/2}h^{-1/2}A_V^2. \label{eq:4.28}
\end{align}
For $h\ge 1$, we have
\begin{align}
\nu^{-1}\norm{\revision{\mathbf{G}}(t,s)\revision{*}\revision{\mathcal N^\sharp}(V,V)}_{L^2}
&\le C_\beta\nu^{-3/2}h^{-3/2}A_V^2, \label{eq:4.29}\\[6pt]
\nu^{-1}\norm{\revision{\nabla_t^\perp\Delta_t^{-1}}\revision{\bigl(\revision{\mathbf{G}}(t,s)\revision{*}\revision{\mathcal N^\sharp}(V,V)\bigr)}}_{L^2}
&\le C_\beta\nu^{-3/2}h^{-1}A_V^2. \label{eq:4.30}
\end{align}
\end{proposition}

\begin{proof}
From Section 4.2, we have
\[
F_1=\revision{v^\sharp\otimes v^\sharp-b^\sharp\otimes b^\sharp},\qquad
F_2=\revision{b^\sharp\otimes v^\sharp-v^\sharp\otimes b^\sharp}.
\]
We begin by listing some useful inequalities.
By the product rule for tensor products and H\"older's inequality,
\[
\sum_{\ell=1}^2\norm{F_\ell}_{L^1}\le C A_V^2,
\qquad
\sum_{\ell=1}^2\norm{F_\ell}_{L^{4/3}}\le C\norm{\revision{V^\sharp}}_{L^4}A_V,
\qquad
\sum_{\ell=1}^2\norm{\revision{\nabla_s}F_\ell}_{L^{4/3}}\le C B_V\norm{\revision{V^\sharp}}_{L^4}.
\]
\revision{Define $K_t^\perp=(-\eta_t,\xi)$. Recall that $p_t=|K_t|^2$ and $\eta_t=\eta_s-h\xi/\nu$.}
\revision{For any scalar function $q=q(X,Y)$ in shear coordinates, we have}
\[
\widehat{\revision{\nabla_t^\perp\Delta_t^{-1}}q}
=-\frac{iK_t^\perp}{p_t}\,\widehat{q},\qquad
\abs{-\frac{iK_t^\perp}{p_t}}
=\frac{\sqrt{\eta_t^2+\xi^2}}{p_t}=p_t^{-1/2}\quad(p_t>0).
\]
For a scalar multiplier $m$ \revision{and $f=f(X,Y)$}, Plancherel's identity, H\"older's
inequality, and the Hausdorff--Young inequality yield
\[
\norm{m\widehat{f}}_{L^2}\le\norm{m}_{L^4}\norm{\widehat{f}}_{L^4}
\le C\norm{m}_{L^4}\norm{f}_{L^{4/3}},
\]
\[
\norm{m\widehat{f}}_{L^2}\le\norm{m}_{L^2}\norm{\widehat{f}}_{L^\infty}
\le\norm{m}_{L^2}\norm{f}_{L^1}.
\]

\noindent\textbf{Step 1. Proof of (\ref*{eq:4.25}).}
By \eqref{eq:3.1} and \eqref{eq:4.21} with $m=1$, $r=4$,
\begin{align*}
\norm{\revision{\mathbf{G}}(t,s)\revision{*}\revision{\mathcal N^\sharp}(V,V)}_{L^2}
&\le C\sum_{\ell=1}^2\norm{\norm{\revision{\widehat{\mathbf{G}}}}p_s^{1/2}
\abs{\revision{\widehat{\nabla_s F_\ell}}}}_{L^2}\\[6pt]
&\le C(1+L)^2\norm{p_s^{1/2}\textcolor{black}{\widehat{\mathbf{E}}}}_{L^4}
\sum_{\ell=1}^2\norm{\revision{\widehat{\nabla_s F_\ell}}}_{L^4}\\[6pt]
&\le C(1+L)^2h^{-1/2-1/4}D_h^{-1/8}
\sum_{\ell=1}^2\norm{\revision{\nabla_s}F_\ell}_{L^{4/3}}\\[6pt]
&\le C(1+L)^2h^{-3/4}D_h^{-1/8}B_V\norm{\revision{V^\sharp}}_{L^4}.
\end{align*}

\noindent\textbf{Step 2. Proof of (\ref*{eq:4.26}).}
By \eqref{eq:global-R},
\[
p_sp_t^{-1/2}\norm{\revision{\widehat{\mathbf{G}}}}
=p_s^{1/2}\sqrt{p_s/p_t}\,\norm{\Rh}\,\textcolor{black}{\widehat{\mathbf{E}}}
\le(1+L)^2p_s^{1/2}\textcolor{black}{\widehat{\mathbf{E}}}.
\]
Therefore,
\begin{align*}
\norm{\revision{\nabla_t^\perp\Delta_t^{-1}}\revision{\bigl(\revision{\mathbf{G}}(t,s)\revision{*}\revision{\mathcal N^\sharp}(V,V)\bigr)}}_{L^2}
&\le C\sum_{\ell=1}^2\norm{p_sp_t^{-1/2}\norm{\revision{\widehat{\mathbf{G}}}}
\abs{\widehat{F_\ell}}}_{L^2}\\[6pt]
&\le C(1+L)^2\norm{p_s^{1/2}\textcolor{black}{\widehat{\mathbf{E}}}}_{L^4}
\sum_{\ell=1}^2\norm{\widehat{F_\ell}}_{L^4}\\[6pt]
&\le C(1+L)^2h^{-3/4}D_h^{-1/8}
\sum_{\ell=1}^2\norm{F_\ell}_{L^{4/3}}\\[6pt]
&\le C(1+L)^2h^{-3/4}D_h^{-1/8}\norm{\revision{V^\sharp}}_{L^4}A_V.
\end{align*}

\noindent\textbf{Step 3. Proof of (\ref*{eq:4.27}) for $h\ge\nu$.}
Lemma \ref{lem:3.4} and \eqref{eq:4.21} give
\[
p_s\norm{\revision{\widehat{\mathbf{G}}}}\le C_\beta(1+L)\sqrt{p_sp_t}\,\textcolor{black}{\widehat{\mathbf{E}}},
\]
\[
\norm{\sqrt{p_sp_t}\,\textcolor{black}{\widehat{\mathbf{E}}}}_{L^2}
\le\tfrac12\bigl(\norm{p_s\textcolor{black}{\widehat{\mathbf{E}}}}_{L^2}
+\norm{p_t\textcolor{black}{\widehat{\mathbf{E}}}}_{L^2}\bigr)
\le C h^{-3/2}D_h^{-1/4}.
\]
Using
\[
1+L\le 2h/\nu,\qquad
D_h^{-1/4}\le 12^{1/4}\,\nu^{1/2}h^{-1/2},
\]
we obtain
\begin{align*}
\nu^{-1}\norm{\revision{\mathbf{G}}(t,s)\revision{*}\revision{\mathcal N^\sharp}(V,V)}_{L^2}
&\le C\nu^{-1}\norm{p_s\norm{\revision{\widehat{\mathbf{G}}}}}_{L^2}
\sum_{\ell=1}^2\norm{F_\ell}_{L^1}\\[6pt]
&\le C_\beta\nu^{-1}(1+L)h^{-3/2}D_h^{-1/4}A_V^2\\[6pt]
&\le C_\beta\nu^{-1}\frac{h}{\nu}h^{-3/2}\nu^{1/2}h^{-1/2}A_V^2
=C_\beta\nu^{-3/2}h^{-1}A_V^2.
\end{align*}

\noindent\textbf{Step 4. Proof of (\ref*{eq:4.28}) for $h\ge\nu$.}
Lemma \ref{lem:3.4} gives
\[
p_sp_t^{-1/2}\norm{\revision{\widehat{\mathbf{G}}}}\le C_\beta(1+L)p_s^{1/2}\textcolor{black}{\widehat{\mathbf{E}}}.
\]
It follows that
\begin{align*}
\nu^{-1}\norm{\revision{\nabla_t^\perp\Delta_t^{-1}}\revision{\bigl(\revision{\mathbf{G}}(t,s)\revision{*}\revision{\mathcal N^\sharp}(V,V)\bigr)}}_{L^2}
&\le C\nu^{-1}\norm{p_sp_t^{-1/2}\norm{\revision{\widehat{\mathbf{G}}}}}_{L^2}
\sum_{\ell=1}^2\norm{F_\ell}_{L^1}\\[6pt]
&\le C_\beta\nu^{-1}(1+L)\norm{p_s^{1/2}\textcolor{black}{\widehat{\mathbf{E}}}}_{L^2}A_V^2\\[6pt]
&\le C_\beta\nu^{-1}(1+L)h^{-1}D_h^{-1/4}A_V^2\\[6pt]
&\le C_\beta\nu^{-1}\frac{h}{\nu}h^{-1}\nu^{1/2}h^{-1/2}A_V^2
=C_\beta\nu^{-3/2}h^{-1/2}A_V^2.
\end{align*}

\noindent\textbf{Step 5. Proof of (\ref*{eq:4.29}) for $h\ge 1$.}
By Lemma \ref{lem:3.2}, the source multipliers corresponding to the four
matrix entries satisfy
\begin{align*}
\nu^{-1}p_s\abs{\textcolor{black}{\widehat{\mathbf{E}}}\textcolor{black}{\widehat{R}_1}}
&\le C_\beta\nu^{-2}p_s\textcolor{black}{\widehat{\mathbf{E}}^{1/2}},
&
\nu^{-1}p_s\abs{\textcolor{black}{\widehat{\mathbf{E}}}\textcolor{black}{\widehat{R}_2}}
&\le C_\beta\nu^{-1}Lp_s\sqrt{p_t}\,\textcolor{black}{\widehat{\mathbf{E}}},\\[6pt]
\nu^{-1}p_s\abs{\textcolor{black}{\widehat{\mathbf{E}}}\textcolor{black}{\widehat{R}_3}}
&\le C_\beta\nu^{-3}\abs{\xi}\textcolor{black}{\widehat{\mathbf{E}}^{1/2}},
&
\nu^{-1}p_s\abs{\textcolor{black}{\widehat{\mathbf{E}}}\textcolor{black}{\widehat{R}_4}}
&\le C_\beta\nu^{-2}p_t\textcolor{black}{\widehat{\mathbf{E}}^{1/2}}.
\end{align*}
By \eqref{eq:4.19} and \eqref{eq:4.21}, we have
\[
p_s\textcolor{black}{\widehat{\mathbf{E}}^{1/2}}\le C h^{-1},\qquad
\norm{p_s\sqrt{p_t}\,\textcolor{black}{\widehat{\mathbf{E}}}}_{L^2}
\le C h^{-1}\norm{\sqrt{p_t}\textcolor{black}{\widehat{\mathbf{E}}^{1/2}}}_{L^2}
\le C h^{-2}D_h^{-1/4}.
\]
Applying \eqref{eq:4.21} and \eqref{eq:4.23} term by term, we obtain
\begin{align*}
\norm{\nu^{-1}p_s\textcolor{black}{\widehat{\mathbf{E}}}\textcolor{black}{\widehat{R}_1}}_{L^2}
&\le C_\beta\nu^{-2}h^{-3/2}D_h^{-1/4}\le C_\beta\nu^{-3/2}h^{-2},\\[6pt]
\norm{\nu^{-1}p_s\textcolor{black}{\widehat{\mathbf{E}}}\textcolor{black}{\widehat{R}_2}}_{L^2}
&\le C_\beta\nu^{-1}Lh^{-2}D_h^{-1/4}\le C_\beta\nu^{-3/2}h^{-3/2},\\[6pt]
\norm{\nu^{-1}p_s\textcolor{black}{\widehat{\mathbf{E}}}\textcolor{black}{\widehat{R}_3}}_{L^2}
&\le C_\beta\nu^{-3}h^{-1}D_h^{-3/4}\le C_\beta\nu^{-3/2}h^{-5/2},\\[6pt]
\norm{\nu^{-1}p_s\textcolor{black}{\widehat{\mathbf{E}}}\textcolor{black}{\widehat{R}_4}}_{L^2}
&\le C_\beta\nu^{-2}h^{-3/2}D_h^{-1/4}\le C_\beta\nu^{-3/2}h^{-2}.
\end{align*}
Hence
\begin{align*}
\nu^{-1}\norm{\revision{\mathbf{G}}(t,s)\revision{*}\revision{\mathcal N^\sharp}(V,V)}_{L^2}
&\le C\sum_{i=1}^4\norm{\nu^{-1}p_s\textcolor{black}{\widehat{\mathbf{E}}}\textcolor{black}{\widehat{R}_i}}_{L^2}
\sum_{\ell=1}^2\norm{F_\ell}_{L^1}\\[6pt]
&\le C_\beta\nu^{-3/2}\bigl(2h^{-2}+h^{-3/2}+h^{-5/2}\bigr)A_V^2\\[6pt]
&\le C_\beta\nu^{-3/2}h^{-3/2}A_V^2.
\end{align*}

\noindent\textbf{Step 6. Proof of (\ref*{eq:4.30}) for $h\ge 1$.}
Take the fixed constant $K$ from Lemma \ref{lem:3.3} and write
\[
\Omega_{\mathrm{ext}}=\{\max(p_s,p_t)\ge K^2\},\qquad
\Omega_{\mathrm{int}}=\{\max(p_s,p_t)<K^2\}.
\]
On $\Omega_{\mathrm{ext}}$, equation \eqref{eq:4.19} and step 4 give
\[
\textcolor{black}{\widehat{\mathbf{E}}}\le e^{-hK^2/12}\textcolor{black}{\widehat{\mathbf{E}}^{1/2}},
\]
\begin{align*}
\norm{\mathbf{1}_{\Omega_{\mathrm{ext}}}\nu^{-1}p_sp_t^{-1/2}
\norm{\revision{\widehat{\mathbf{G}}}}}_{L^2}
&\le C_\beta\nu^{-1}(1+L)e^{-hK^2/12}
\norm{\sqrt{p_s}\textcolor{black}{\widehat{\mathbf{E}}^{1/2}}}_{L^2}\\
&\le C_\beta\nu^{-3/2}h^{-1/2}e^{-hK^2/12}
\le C_\beta\nu^{-3/2}h^{-1}.
\end{align*}
On $\Omega_{\mathrm{int}}$, the inequality
$\revision{\ddot p_r}=2\xi^2/\nu^2\ge 0$ implies
\[
p_r\le\frac{t-r}{h}\,p_s+\frac{r-s}{h}\,p_t<K^2
\qquad(s\le r\le t).
\]
For $\xi\ne0$, let $c=\nu\eta/\xi$. Then
$p_r=\lvert\xi\rvert^2\bigl(1+(r-c)^2/\nu^2\bigr)$.
We distinguish the three cases $t\le c$,
$s\ge c$, and $s<c<t$.

\emph{(i) Same-side incoming propagation: $t\le c$.}
By Lemma \ref{lem:3.1}, we have $\norm{\Rh}\le 1$. Combining this
with \eqref{eq:4.22},
\[
\norm{\mathbf{1}_{\Omega_{\mathrm{int}}\cap\{t\le c\}}
\nu^{-1}p_sp_t^{-1/2}\norm{\revision{\widehat{\mathbf{G}}}}}_{L^2}
\le C\nu^{-1}\norm{p_sp_t^{-1/2}\textcolor{black}{\widehat{\mathbf{E}}}}_{L^2}
\le C\nu^{-1}h^{-1}\le C\nu^{-3/2}h^{-1}.
\]

\emph{(ii) Same-side outgoing propagation: $s\ge c$.}
In this case, $\Rh$ satisfies $\norm{\Rh}\le p_t/p_s$, so
\begin{align*}
\norm{\mathbf{1}_{\Omega_{\mathrm{int}}\cap\{s\ge c\}}
\nu^{-1}p_sp_t^{-1/2}\norm{\revision{\widehat{\mathbf{G}}}}}_{L^2}
&\le C\nu^{-1}\norm{\sqrt{p_t}\textcolor{black}{\widehat{\mathbf{E}}}}_{L^2}\\[6pt]
&\le C\nu^{-1}h^{-1}D_h^{-1/4}
\le C\nu^{-1/2}h^{-3/2}\le C\nu^{-3/2}h^{-1}.
\end{align*}

\emph{(iii) Propagation across the center: $s<c<t$.}
In this case,
\[
\lvert\eta_t\rvert+\lvert\eta_s\rvert=L\lvert\xi\rvert,\qquad
\frac{\lvert\eta_t\rvert}{\lvert\xi\rvert}\le L,\qquad
\lvert\eta_t\rvert,\lvert\xi\rvert\le\sqrt{p_t},\qquad
\lvert\xi\rvert+\lvert\eta_t\rvert\le\sqrt{2p_t}.
\]
By \eqref{eq:3.11}, we have
$\norm{\Rh}\le C_\beta(T+B)$, and
\begin{align*}
\frac{p_s}{\sqrt{p_t}}\,T
&=\frac{p_s}{\sqrt{p_t}}+\frac{p_s\lvert\eta_t\rvert^2}{\sqrt{p_t}}
+\frac{p_s\lvert\eta_t\rvert\lvert\xi\rvert}{\sqrt{p_t}}
+\frac{p_s\lvert\eta_t\rvert^3}{\lvert\xi\rvert\sqrt{p_t}}\\
&\quad+\frac{\lvert\eta_t\rvert\lvert\xi\rvert^2}{\sqrt{p_t}}
+\frac{\lvert\eta_t\rvert^3}{\sqrt{p_t}}\\[6pt]
&\le\frac{p_s}{\sqrt{p_t}}+(1+L)p_s\sqrt{p_t}+p_s \lvert\xi\rvert+\lvert\xi\rvert^2+p_t,\\[6pt]
\frac{p_s}{\sqrt{p_t}}\,B
&=p_s\left(1+\frac{\lvert\eta_t\rvert}{\lvert\xi\rvert}\right)
+\lvert\xi\rvert+\lvert\eta_t\rvert
\le(1+L)p_s+\sqrt{2p_t}.
\end{align*}
Using $\lvert\xi\rvert\le\sqrt{p_t}$, equation \eqref{eq:4.22}, and the calculations in
step 5,
\begin{align*}
\norm{\mathbf{1}_{\Omega_{\mathrm{int}}\cap\{s<c<t\}}
\nu^{-1}p_sp_t^{-1/2}T\textcolor{black}{\widehat{\mathbf{E}}}}_{L^2}
&\le C_\beta\nu^{-1}\bigl[h^{-1}+(1+L)h^{-2}D_h^{-1/4}
+h^{-3/2}D_h^{-1/4}\bigr]\\[6pt]
&\le C_\beta\bigl[\nu^{-1}h^{-1}+\nu^{-3/2}h^{-3/2}
+\nu^{-1/2}h^{-2}\bigr]\\[6pt]
&\le C_\beta\nu^{-3/2}h^{-1},
\end{align*}
\begin{align*}
\norm{\mathbf{1}_{\Omega_{\mathrm{int}}\cap\{s<c<t\}}
\nu^{-1}p_sp_t^{-1/2}B\textcolor{black}{\widehat{\mathbf{E}}}}_{L^2}
&\le C_\beta\nu^{-1}\bigl[(1+L)h^{-3/2}D_h^{-1/4}
+h^{-1}D_h^{-1/4}\bigr]\\[6pt]
&\le C_\beta\bigl[\nu^{-3/2}h^{-1}+\nu^{-1/2}h^{-3/2}\bigr]
\le C_\beta\nu^{-3/2}h^{-1}.
\end{align*}
Adding the contributions from all regions gives
\[
\norm{\nu^{-1}p_sp_t^{-1/2}\norm{\revision{\widehat{\mathbf{G}}}}}_{L^2}
\le C_\beta\nu^{-3/2}h^{-1},
\]
\[
\nu^{-1}\norm{\revision{\nabla_t^\perp\Delta_t^{-1}}\revision{\bigl(\revision{\mathbf{G}}(t,s)\revision{*}\revision{\mathcal N^\sharp}(V,V)\bigr)}}_{L^2}
\le C\norm{\nu^{-1}p_sp_t^{-1/2}\norm{\revision{\widehat{\mathbf{G}}}}}_{L^2}
\sum_{\ell=1}^2\norm{F_\ell}_{L^1}
\le C_\beta\nu^{-3/2}h^{-1}A_V^2.
\]
\end{proof}

\subsection{Auxiliary Estimates}

In this subsection, we establish estimates used to close the bounds for
the nonlinear Duhamel integral. We begin with product estimates.

\begin{lemma}\label{lem:4.7}
Fix $T>0$. For every $0\le s\le T$, we have
\begin{align}
A_V(s)^2 &\le \w(s)^{-1}\XV_V(T)^2, \label{eq:4.31}\\[6pt]
A_V(s)B_V(s) &\le \nu^{-1/3}\w(s)^{-1}(1+s)^{-1/2}\XV_V(T)^2,
\label{eq:4.32}\\[6pt]
\norm{\revision{V^\sharp}(s)}_{L^4}\norm{\revision{V^\sharp}(s)}_{L^2}
&\le C\nu^{-1/6}\w(s)^{-1}(1+s)^{-1/4}\XV_V(T)^2, \label{eq:4.33}\\[6pt]
\norm{\revision{\nabla_s V^\sharp}(s)}_{L^2}\norm{\revision{V^\sharp}(s)}_{L^4}
&\le C\nu^{-1/2}\w(s)^{-1}(1+s)^{-3/4}\XV_V(T)^2. \label{eq:4.34}
\end{align}
\end{lemma}

\begin{proof}
\revision{Applying the two-dimensional Gagliardo--Nirenberg inequality to $V(s)$ and using the shear change of variables, whose Jacobian is one} (see \cite{Nirenberg1959}), we obtain
\[
\norm{\revision{V^\sharp}(s)}_{L^4}\le C\norm{\revision{V^\sharp}(s)}_{L^2}^{1/2}
\norm{\revision{\nabla_s V^\sharp}(s)}_{L^2}^{1/2}
=CA_V(s)^{1/2}B_V(s)^{1/2}.
\]
By the definition of $\XV_V(T)$ and the inequality
\[
\sqrt{(s+\theta)(1+s)}=\nu^{1/3}\w(s)^{1/2}(1+s)^{1/2},
\]
we have
\[
A_V(s)\le\w(s)^{-1/2}\XV_V(T),\qquad
B_V(s)\le\nu^{-1/3}\w(s)^{-1/2}(1+s)^{-1/2}\XV_V(T).
\]
Therefore,
\[
\norm{\revision{V^\sharp}(s)}_{L^4}\le C\nu^{-1/6}\w(s)^{-1/2}(1+s)^{-1/4}\XV_V(T).
\]
Substituting these estimates into the left-hand sides of
\eqref{eq:4.31}--\eqref{eq:4.34} proves the result.
\end{proof}
We next establish several time-integral estimates, which are used to close the bounds for the nonlinear Duhamel integral.
\begin{lemma}\label{lem:4.8}
Let $\w(t)=1+t/\theta$, $\theta=\nu^{2/3}$, and
$L_\nu=1+\abs{\log\nu}$. All constants below are independent of $\nu$:
\begin{align}
\sup_{t\ge 0}\,\w(t)^{1/2}
\int_{\max(0,t-1)}^t(t-s)^{-1/2}\w(s)^{-1}\,ds
&\le C\theta^{1/2}L_\nu, \label{eq:4.35}\\[6pt]
\sup_{t\ge 0}\,\w(t)^{1/2}(1+t)^{1/2}
\int_{\max(0,t-1)}^t
\frac{(t-s)^{-1/2}\w(s)^{-1}}{(1+s)^{1/2}}\,ds
&\le C\theta^{1/2}L_\nu, \label{eq:4.36}\\[6pt]
\sup_{t\ge 1}\,\w(t)^{1/2}
\int_0^{t-1}(t-s)^{-1}\w(s)^{-1}\,ds
&\le C\theta^{1/2}L_\nu. \label{eq:4.37}
\end{align}
Moreover, for $\gamma=3/2$,
\begin{equation}\label{eq:4.38}
\sup_{t\ge 1}\sqrt{(t+\theta)(1+t)}
\int_0^{t-1}(t-s)^{-\gamma}\w(s)^{-1}\,ds
\le C_\gamma\theta L_\nu.
\end{equation}
\end{lemma}

\begin{proof}
We first prove \eqref{eq:4.35}. If $0\le t\le 2$, let $u=\sqrt{t-s}$.
Then
\begin{align*}
\w(t)^{1/2}\int_{\max(0,t-1)}^t
(t-s)^{-1/2}\w(s)^{-1}\,ds
&\le\sqrt{\frac{t+\theta}{\theta}}
\int_0^t\frac{\theta(t-s)^{-1/2}}{s+\theta}\,ds\\[6pt]
&=2\sqrt{\theta}(t+\theta)\int_0^{\sqrt{t}}
\frac{du}{t+\theta-u^2}\\[6pt]
&=\sqrt{\theta}\log\frac{\sqrt{t+\theta}+\sqrt{t}}
{\sqrt{t+\theta}-\sqrt{t}}
=2\sqrt{\theta}\log\frac{\sqrt{t+\theta}+\sqrt{t}}{\sqrt{\theta}}\\[6pt]
&\le 2\sqrt{\theta}\Bigl[\log(\sqrt{3}+\sqrt{2})+\tfrac12
\abs{\log\theta}\Bigr]
\le C\sqrt{\theta}\,L_\nu.
\end{align*}

If $t>2$, the inequalities $t-1\le s\le t$ imply $s\ge t/2$, and hence
\[
\frac{\w(t)}{\w(s)}=\frac{t+\theta}{s+\theta}\le 2.
\]
\[
\w(t)^{1/2}\int_{t-1}^t(t-s)^{-1/2}\w(s)^{-1}\,ds
\le 2\w(t)^{-1/2}\int_0^1h^{-1/2}\,dh
=4\sqrt{\frac{\theta}{t+\theta}}
\le C\sqrt{\theta}\,L_\nu.
\]

Next, we prove \eqref{eq:4.36}. For
$\max(0,t-1)\le s\le t$,
\[
0\le t-s\le 1,\qquad
\frac{1+t}{1+s}=1+\frac{t-s}{1+s}\le 2.
\]
By \eqref{eq:4.35},
\begin{align*}
&\ \ \ \w(t)^{1/2}(1+t)^{1/2}\int_{\max(0,t-1)}^t
\frac{(t-s)^{-1/2}\w(s)^{-1}}{(1+s)^{1/2}}\,ds\\
&\le\sqrt{2}\,\w(t)^{1/2}\int_{\max(0,t-1)}^t
(t-s)^{-1/2}\w(s)^{-1}\,ds
\le C\sqrt{\theta}\,L_\nu.
\end{align*}

We next prove \eqref{eq:4.37}. For $t\ge 1$,
\[
\frac{\theta}{(t-s)(s+\theta)}
=\frac{\theta}{t+\theta}\Bigl(\frac{1}{t-s}+\frac{1}{s+\theta}\Bigr),
\qquad t+\theta-1\le t.
\]
Therefore,
\begin{align*}
\w(t)^{1/2}\int_0^{t-1}(t-s)^{-1}\w(s)^{-1}\,ds
&=\frac{\sqrt{\theta}}{\sqrt{t+\theta}}
\Bigl[\log t+\log\frac{t+\theta-1}{\theta}\Bigr]\\[6pt]
&\le\frac{\sqrt{\theta}}{\sqrt{t}}
\bigl(2\log t+\abs{\log\theta}\bigr)\\[6pt]
&\le\sqrt{\theta}\Bigl(\frac{4}{e}+\abs{\log\theta}\Bigr)
\le C\sqrt{\theta}\,L_\nu,
\qquad
\sup_{t\ge 1}\frac{\log t}{\sqrt{t}}=\frac{2}{\sqrt{e}}.
\end{align*}

Finally, we prove \eqref{eq:4.38}. For $t\ge 1$ and $\gamma=3/2$,
\[
\sqrt{(t+\theta)(1+t)}\le 2t,\qquad
\log\Bigl(1+\frac{t}{2\theta}\Bigr)\le\log 2+\log t+\abs{\log\theta},
\]
\[
t^{1-\gamma}\le 1,\qquad
\sup_{t\ge 1}t^{1-\gamma}\log t=\frac{1}{e(\gamma-1)}.
\]
For $0\le s\le\min(t/2,t-1)$, we have $t-s\ge t/2$, so
\begin{align*}
2t\int_0^{\min(t/2,t-1)}\frac{\theta(t-s)^{-\gamma}}{s+\theta}\,ds
&\le 2^{\gamma+1}\theta t^{1-\gamma}\int_0^{t/2}\frac{ds}{s+\theta}\\[6pt]
&=2^{\gamma+1}\theta t^{1-\gamma}\log\Bigl(1+\frac{t}{2\theta}\Bigr)\\[6pt]
&\le 2^{\gamma+1}\theta\Bigl[\log 2+\frac{1}{e(\gamma-1)}
+\abs{\log\theta}\Bigr]
\le C_\gamma\theta L_\nu.
\end{align*}
If $t>2$, then
\[
2t\int_{t/2}^{t-1}\frac{\theta(t-s)^{-\gamma}}{s+\theta}\,ds
\le 4\theta\int_{t/2}^{t-1}(t-s)^{-\gamma}\,ds
=4\theta\int_1^{t/2}h^{-\gamma}\,dh
\le\frac{4\theta}{\gamma-1}\le C_\gamma\theta L_\nu.
\]
When $1\le t\le 2$, we have $\min(t/2,t-1)=t-1$. Combining the estimates
above yields
\[
\sup_{t\ge 1}\sqrt{(t+\theta)(1+t)}
\int_0^{t-1}(t-s)^{-\gamma}\w(s)^{-1}\,ds
\le C_\gamma\theta L_\nu.
\]
\end{proof}

\subsection{Estimates for the Nonlinear Duhamel Integral}

In this subsection, we estimate the integral of the nonlinear terms in the
two-dimensional incompressible MHD equations. Write
\[
\revision{U_{\mathrm{nl}}^\sharp}(t)=\nu^{-1}\int_0^t\revision{\revision{\mathbf{G}}(t,s)\revision{*}\revision{\mathcal N^\sharp}(V,V)\revision{(s)}}\dd s,
\qquad
\revision{V_{\mathrm{nl}}^\sharp}=\revision{\nabla_t^\perp\Delta_t^{-1}}\revision{U_{\mathrm{nl}}^\sharp}.
\]

We have the following proposition.

\begin{proposition}\label{prop:4.9}
For every finite $T$,
\begin{equation}\label{eq:4.39}
\XV_{V_{\mathrm{nl}}}(T)\le C_B\,\nu^{-7/6}L_\nu\,\XV_V(T)^2.
\end{equation}
\end{proposition}

\begin{proof}
Fix $0\le t\le T$, write $P=\XV_V(T)^2$, and let
\[
I_1(t)=[\max\{0,t-\nu\},\,t],
\]
\[
I_2(t)=
\begin{cases}
[\max\{0,t-1\},\,t-\nu], & t>\nu,\\[6pt]
\varnothing, & 0\le t\le\nu,
\end{cases}
\qquad
I_3(t)=
\begin{cases}
[0,\,t-1], & t>1,\\[6pt]
\varnothing, & 0\le t\le 1.
\end{cases}
\]
\[
\revision{U_j^\sharp}(t)=\nu^{-1}\int_{I_j(t)}\revision{\revision{\mathbf{G}}(t,s)\revision{*}\revision{\mathcal N^\sharp}(V,V)\revision{(s)}}\dd s,
\qquad
\revision{V_j^\sharp}(t)=\revision{\nabla_t^\perp\Delta_t^{-1}}\revision{U_j^\sharp}(t)\quad(j=1,2,3).
\]
Then
\[
\revision{U_{\mathrm{nl}}^\sharp}(t)=\sum_{j=1}^3\revision{U_j^\sharp}(t),\qquad
\revision{V_{\mathrm{nl}}^\sharp}(t)=\sum_{j=1}^3\revision{V_j^\sharp}(t).
\]
In what follows, write $h=t-s$.

\noindent\textbf{Step 1. $\max\{0,t-\nu\}\le s\le t$.}
Since $\nu\le\theta\le 1$,
\[
(1+h/\nu)^2\le 4,\qquad
D_h^{-1/8}\le 1,\qquad
\frac{\w(t)}{\w(s)}=1+\frac{h}{s+\theta}\le 2,\qquad
\frac{1+t}{1+s}\le 2.
\]
By \eqref{eq:4.26} and \eqref{eq:4.33},
\begin{align*}
\w(t)^{1/2}\norm{\revision{V_1^\sharp}(t)}_{L^2}
&\le C\nu^{-7/6}P\int_{I_1(t)}h^{-3/4}\w(t)^{1/2}\w(s)^{-1}
(1+s)^{-1/4}\,ds\\
&\le C\nu^{-7/6}P\int_0^{1/\nu}h^{-3/4}\,dh
\le C\nu^{-7/6+1/4}P=C\nu^{-11/12}P.
\end{align*}
Also,
\begin{align*}
\sqrt{(t+\theta)(1+t)}\,\w(s)^{-1}(1+s)^{-3/4}
&=\nu^{1/3}\w(t)^{1/2}(1+t)^{1/2}\w(s)^{-1}(1+s)^{-3/4}\\
&\le 2\nu^{1/3}\w(s)^{-1/2}(1+s)^{-1/4}\le 2\nu^{1/3}.
\end{align*}
By \eqref{eq:4.25} and \eqref{eq:4.34},
\begin{align*}
\sqrt{(t+\theta)(1+t)}\,\norm{\revision{U_1^\sharp}(t)}_{L^2}
&\le C\nu^{-1-1/2+1/3}P\int_0^\nu h^{-3/4}\,dh\\[6pt]
&\le C\nu^{-1-1/2+1/3+1/4}P=C\nu^{-11/12}P.
\end{align*}

\noindent\textbf{Step 2. $\max\{0,t-1\}\le s\le t-\nu$, $t>\nu$.}
By \eqref{eq:4.28}, \eqref{eq:4.31}, and \eqref{eq:4.35},
\begin{align*}
\w(t)^{1/2}\norm{\revision{V_2^\sharp}(t)}_{L^2}
&\le C_\beta\nu^{-3/2}P\,\w(t)^{1/2}
\int_{I_2(t)}(t-s)^{-1/2}\w(s)^{-1}\,ds\\[6pt]
&\le C_\beta\nu^{-3/2}\theta^{1/2}L_\nu P
=C_\beta\nu^{-7/6}L_\nu P.
\end{align*}

We next prove
\begin{equation}\label{eq:4.40}
\sup_{t\ge 0}\sqrt{(t+\theta)(1+t)}
\int_{I_2(t)}(t-s)^{-1}\w(s)^{-1}\,ds
\le C\sqrt{\theta}\,L_\nu.
\end{equation}

If $0\le t\le\nu$, then $I_2(t)=\varnothing$. If $\nu<t\le 2$, then
\[
0\le\log\frac{t}{\nu}\le\log 2+\abs{\log\nu},\qquad
0\le\log\frac{t+\theta-\nu}{\theta}\le\log 3+\abs{\log\theta}
\le C L_\nu,
\]
\begin{align*}
\sqrt{(t+\theta)(1+t)}
\int_{I_2(t)}(t-s)^{-1}\w(s)^{-1}\,ds
&\le\sqrt{(t+\theta)(1+t)}
\int_0^{t-\nu}\frac{\theta\,ds}{(t-s)(s+\theta)}\\[6pt]
&=\theta\sqrt{\frac{1+t}{t+\theta}}
\Bigl[\log\frac{t}{\nu}+\log\frac{t+\theta-\nu}{\theta}\Bigr]\\[6pt]
&\le C\frac{\theta}{\sqrt{t+\theta}}\,L_\nu
\le C\sqrt{\theta}\,L_\nu.
\end{align*}

If $t>2$, then $s\ge t-1\ge t/2$ on $I_2(t)$, so
\[
\sqrt{(t+\theta)(1+t)}\,\w(s)^{-1}
=\frac{\theta\sqrt{(t+\theta)(1+t)}}{s+\theta}
\le\frac{2\theta t}{s+\theta}\le 4\theta,
\]
\[
\sqrt{(t+\theta)(1+t)}
\int_{I_2(t)}(t-s)^{-1}\w(s)^{-1}\,ds
\le 4\theta\int_\nu^1h^{-1}\,dh
=4\theta\abs{\log\nu}\le 4\sqrt{\theta}\,L_\nu.
\]

By \eqref{eq:4.27}, \eqref{eq:4.31}, and \eqref{eq:4.40},
\begin{align*}
\sqrt{(t+\theta)(1+t)}\,\norm{\revision{U_2^\sharp}(t)}_{L^2}
&\le C_\beta\nu^{-3/2}P\sqrt{(t+\theta)(1+t)}
\int_{I_2(t)}(t-s)^{-1}\w(s)^{-1}\,ds\\[6pt]
&\le C_\beta\nu^{-3/2}\theta^{1/2}L_\nu P
=C_\beta\nu^{-7/6}L_\nu P.
\end{align*}

\noindent\textbf{Step 3. $0\le s\le t-1$, $t>1$.}
When $t\le 1$, we have $I_3(t)=\varnothing$. For $t>1$, equations
\eqref{eq:4.30}, \eqref{eq:4.31}, and \eqref{eq:4.37} give
\begin{align*}
\w(t)^{1/2}\norm{\revision{V_3^\sharp}(t)}_{L^2}
&\le C_\beta\nu^{-3/2}P\,\w(t)^{1/2}
\int_0^{t-1}(t-s)^{-1}\w(s)^{-1}\,ds\\[6pt]
&\le C_\beta\nu^{-3/2}\theta^{1/2}L_\nu P
=C_\beta\nu^{-7/6}L_\nu P.
\end{align*}
By \eqref{eq:4.29}, \eqref{eq:4.31}, and \eqref{eq:4.38} with
$\gamma=3/2$,
\begin{align*}
\sqrt{(t+\theta)(1+t)}\,\norm{\revision{U_3^\sharp}(t)}_{L^2}
&\le C_\beta\nu^{-3/2}P\sqrt{(t+\theta)(1+t)}
\int_0^{t-1}(t-s)^{-3/2}\w(s)^{-1}\,ds\\[6pt]
&\le C_\beta\nu^{-3/2}\theta L_\nu P
=C_\beta\nu^{-5/6}L_\nu P.
\end{align*}

Since $0<\nu\le 1$ and $L_\nu\ge 1$,
\[
\nu^{-11/12}\le\nu^{-7/6}L_\nu,\qquad
\nu^{-5/6}L_\nu\le\nu^{-7/6}L_\nu.
\]
Therefore,
\begin{align*}
\XV_{V_{\mathrm{nl}}}(T)
&\le\sum_{j=1}^3\sup_{0\le t\le T}
\Bigl[\w(t)^{1/2}\norm{\revision{V_j^\sharp}(t)}_{L^2}
+\sqrt{(t+\theta)(1+t)}\,\norm{\revision{U_j^\sharp}(t)}_{L^2}\Bigr]\\[6pt]
&\le C_\beta\bigl(\nu^{-11/12}+\nu^{-7/6}L_\nu+\nu^{-5/6}L_\nu\bigr)P\\[6pt]
&\le C_B\,\nu^{-7/6}L_\nu\,\XV_V(T)^2.
\end{align*}
\end{proof}

\subsection{Local Existence, Bootstrap Argument, and Global Existence}
Having obtained the \revision{Duhamel's formula} and estimates for the linear and nonlinear parts, we now prove the main theorem. After establishing the existence of local solution, we use the bootstrap argument and the estimates obtained before to prove global existence of solution, thereby completing the proof of the main theorem.
\subsubsection{Local Well-Posedness and the Continuation Criterion}

\begin{theorem}[Local well-posedness and the $H^1$ continuation criterion]
	\label{thm:4.10}
	Fix $0<\nu\le 1$ and $\beta\neq 0$. Given any initial time $t_0\ge 0$ and
	real-valued initial data $V_0=(v_0,b_0)\in H^1(\R^2)$ satisfying
	$\nabla\cdot v_0=\nabla\cdot b_0=0$, for every
	$L_0\ge\max\{1,\norm{V_0}_{H^1}\}$, there exists
	$\ell=\ell(\nu,\beta,L_0)>0$, independent of $t_0$, such that \eqref{eq:perturbation}
	has a unique continuous $H^1$ mild solution on $[t_0,t_0+\ell]$. Its
	vorticity--current pair satisfies
	\begin{equation}\label{eq:4.41}
		U(t)=\mathbf{G}(t,t_0)\revision{*} U_0+\frac{1}{\nu}\int_{t_0}^t
		\bigl(\mathbf{G}(t,s)\revision{*}\mathcal{N}(V,V)(s)\bigr)\,ds,
		\qquad
		U_0=\begin{pmatrix}\nabla^\perp\cdot v_0\\[6pt]
			\nabla^\perp\cdot b_0\end{pmatrix}.
	\end{equation}
	Let $[t_0,T_{\max})$ be the maximal interval of existence. If
	$T_{\max}<\infty$, then
	\begin{equation}\label{eq:4.42}
		\sup_{t_0\le t<T_{\max}}\norm{V(t)}_{H^1}=\infty.
	\end{equation}
\end{theorem}
\subsubsection{Bootstrap Argument}

Let $V$ be the maximal local solution starting at $t=0$, and denote its
maximal existence time by $T_{\max}$. For $T<T_{\max}$, write
\[
\mathcal{X}(T)=\XV_V(T),\qquad
A=C_L\mathcal{I}.
\]
Here $C_L$ is the constant in Lemma \ref{lem:4.3}; $\mathcal{X}(T)$ is
finite for every finite $T<T_{\max}$.

\begin{proposition}\label{prop:4.11}
If
\begin{equation}\label{eq:4.43}
\mathcal{I}\le\frac{1}{8C_LC_B}\,\frac{\nu^{7/6}}{L_\nu},
\end{equation}
then, for every $0<T<T_{\max}$,
\[
\mathcal{X}(T)\le 2A
\quad\Longrightarrow\quad
\mathcal{X}(T)\le\frac{3}{2}A.
\]
\end{proposition}

\begin{proof}
By Duhamel's formula and the Biot--Savart law,
\[
\revision{V^\sharp}(t)=\revision{V_L^\sharp}(t)+\frac{1}{\nu}\int_0^t
\revision{\nabla_t^\perp\Delta_t^{-1}}\revision{\bigl(\revision{\mathbf{G}}(t,s)\revision{*}\revision{\mathcal N^\sharp}(V,V)(s)\bigr)}\,ds.
\]
Lemma \ref{lem:4.3} and Proposition \ref{prop:4.9} give
\begin{equation}\label{eq:4.44}
\mathcal{X}(T)\le A+C_B\nu^{-7/6}L_\nu\mathcal{X}(T)^2.
\end{equation}
Under the assumption $\mathcal{X}(T)\le 2A$, the right-hand side is
bounded by $A+4C_B\nu^{-7/6}L_\nu A^2$. By \eqref{eq:4.43},
\[
C_B\nu^{-7/6}L_\nu A=C_BC_L\nu^{-7/6}L_\nu\mathcal{I}\le\frac{1}{8}.
\]
Substitution into the preceding estimate yields
$\mathcal{X}(T)\le A+4A/8=3A/2$.
\end{proof}

\subsubsection{Proof of the Main Theorem}

\begin{proof}[\revision{\textnormal{\textbf{Proof of Theorem~\ref*{thm:main}}}}]
Take $c=(8C_LC_B)^{-1}$. Theorem \ref{thm:4.10} gives a unique maximal
local solution. In what follows, assume $A=C_L\mathcal{I}>0$.

Let
\[
T_*=\sup\{T\in(0,T_{\max}):\mathcal{X}(T)\le 2A\}.
\]
This set is nonempty, and $\mathcal{X}(T)$ is nondecreasing. For every
$T<T_*$, Proposition \ref{prop:4.11} gives $\mathcal{X}(T)\le 3A/2$. If
$T_*<T_{\max}$, continuity gives $\mathcal{X}(T_*)\le 3A/2<2A$; by
continuity again, the inequality $\mathcal{X}(T)<2A$ extends to some
$T>T_*$, contradicting its definition. Thus $T_*=T_{\max}$, and
$\mathcal{X}(T)\le 3A/2$ for all $T<T_{\max}$.

Since $\w(t)\ge 1$ and $\sqrt{(t+\theta)(1+t)}\ge\sqrt{\theta}=\nu^{1/3}$,
\[
\revision{\norm{V^\sharp(t)}_{L^2}+\norm{\nabla_tV^\sharp(t)}_{L^2}}=A_V(t)+B_V(t)\le\nu^{-1/3}\mathcal{X}(t)
\le\frac{3}{2}C_L\nu^{-1/3}\mathcal{I}.
\]
For fixed $\nu>0$, the right-hand side is finite. If $T_{\max}<\infty$,
this contradicts the continuation criterion in Theorem \ref{thm:4.10}.
Hence $T_{\max}=\infty$. \revision{The inverse shear change of variables yields the solution and estimates stated in Theorem~\ref*{thm:main}.}
\end{proof}
\newpage
\appendix
\section{Appendix: Fundamental solutions based at \texorpdfstring{$z_s$}{zs}}
\label{app:scalar}
\setcounter{subsection}{0}

Throughout this appendix, fix $z_s\in\R$, let $a=|\beta\xi|\ge0$, and write
\begin{equation}\label{eq:scalar-equation}
V(z)=\frac1{(1+z^2)^2},\qquad U''(z)+(a^2-V(z))U(z)=0.
\end{equation}
We denote by $\Phi_s,\Psi_s$ the unique solutions with
\begin{equation}\label{eq:scalar-ivp}
\Phi_s(z_s)=1,\quad\Phi_s'(z_s)=0;\qquad
\Psi_s(z_s)=0,\quad\Psi_s'(z_s)=1.
\end{equation}
Their Wronskian is one, so every solution has the representation
\[
U(z)=U(z_s)\Phi_s(z)+U'(z_s)\Psi_s(z).
\]
All derivatives in this appendix are with respect to $z$. We work on
$z\le z_s$, corresponding to $s\le t$. All comparison constants below
are uniform in $a\ge0$.

\subsection{A zero-energy comparison principle}
Consider the auxiliary equation
\begin{equation}\label{eq:zero-energy-equation}
y''-V(z)y=0.
\end{equation}
The functions
\[
f_1(z)=\sqrt{1+z^2},\qquad f_2(z)=\sqrt{1+z^2}\arctan z
\]
are linearly independent solutions: direct differentiation gives
$f_j''=Vf_j$ and $f_1f_2'-f_1'f_2=1$. Thus the zero-energy solutions
with respective data $(1,0)$ and $(0,1)$ at $z_s$ are
\begin{equation}\label{eq:zero-energy-solutions}
\begin{aligned}
\varphi_s(z)&=\frac{\sqrt{1+z^2}}{\sqrt{1+z_s^2}}
 \bigl[1-z_s(\arctan z-\arctan z_s)\bigr],\\[6pt]
\psi_s(z)&=\sqrt{1+z_s^2}\sqrt{1+z^2}
 (\arctan z-\arctan z_s).
\end{aligned}
\end{equation}
For $z\le z_s$, put $\delta(z)=\arctan z_s-\arctan z\in[0,\pi)$.
Then
\[
\varphi_s(z)=\sqrt{\frac{1+z^2}{1+z_s^2}}(1+z_s\delta(z)).
\]
The bracket is positive. If $z_s\ge0$ this is immediate. If $z_s<0$,
then $z\le z_s<0$ and
\[
\delta(z)=\int_z^{z_s}\frac{du}{1+u^2}
<\int_{-\infty}^{z_s}\frac{du}{u^2}=-\frac1{z_s}.
\]
Thus $1+z_s\delta(z)>0$. Positivity also follows from the first-zero
argument in Lemma~\ref{lem:Phi-comparison} below. Consequently,
\[
\varphi_s(z)>0,\qquad\varphi_s'(z)\le0\qquad(z\le z_s).
\]
Similarly $\psi_s(z)<0$ for $z<z_s$. Since $\psi_s''=V\psi_s<0$,
we have $\psi_s'(z)\ge\psi_s'(z_s)=1$.

We will use the bounds
\begin{align}
0\le-\varphi_s'(z)
&=\int_z^{z_s}V(u)\varphi_s(u)\,du
 \le\frac{1+\pi|z_s|}{\sqrt{1+z_s^2}},
\label{eq:zero-Phi-derivative}\\[6pt]
1\le\psi_s'(z)
&=1+\int_z^{z_s}V(u)[-\psi_s(u)]\,du
 \le\pi\sqrt{1+z_s^2}.
\label{eq:zero-Psi-derivative}
\end{align}
For completeness, differentiation of~\eqref{eq:zero-energy-solutions}
gives
\[
\varphi_s'(z)=
\frac{z(1+z_s\delta(z))-z_s}{\sqrt{1+z_s^2}\sqrt{1+z^2}}.
\]
Since $\varphi_s''=V\varphi_s>0$, this derivative increases to zero at
$z_s$. Its limit at $-\infty$ is
\[
-\frac{1+z_s(\arctan z_s+\pi/2)}{\sqrt{1+z_s^2}},
\]
which proves~\eqref{eq:zero-Phi-derivative}. Also
\[
\psi_s'(z)=\sqrt{1+z_s^2}
\frac{1+z(\arctan z-\arctan z_s)}{\sqrt{1+z^2}}.
\]
Because $\psi_s''<0$ on $z<z_s$, this derivative decreases as $z$
increases, and
\[
\psi_s'(z)\le\lim_{u\to-\infty}\psi_s'(u)
=\sqrt{1+z_s^2}(\arctan z_s+\pi/2)
\le\pi\sqrt{1+z_s^2}.
\]
This proves the sharper constant $\pi$ directly, rather than relying on
a coarser bound from the triangle inequality.

\subsection{Estimate for \texorpdfstring{$\Phi_s$}{Phi-s}}

\begin{proposition}[Bounds for $\Phi_s$]\label{thm:Phi}
For every $a\ge0$ and $z\le z_s$,
\begin{align}
|\Phi_s(z)|&\le1+(z_s-z)\frac{1+\pi|z_s|}{\sqrt{1+z_s^2}},
\label{eq:Phi-value-bound}\\
|\Phi_s'(z)|&\le a+\frac{1+\pi|z_s|}{\sqrt{1+z_s^2}}.
\label{eq:Phi-derivative-bound}
\end{align}
\end{proposition}

We first compare the initial-value problems
\begin{equation}\label{eq:Phi-comparison-ivps}
\begin{aligned}
&\Phi_s''+(a^2-V)\Phi_s=0,&
&\Phi_s(z_s)=1,\quad\Phi_s'(z_s)=0,\\[6pt]
&\varphi_s''-V\varphi_s=0,&
&\varphi_s(z_s)=1,\quad\varphi_s'(z_s)=0.
\end{aligned}
\end{equation}
The solutions are real-valued for these real initial data. The energy
calculation below is also valid for complex-valued functions.

\begin{lemma}\label{lem:Phi-comparison}
For each $z\le z_s$,
\begin{equation}\label{eq:Phi-comparison}
|\Phi_s(z)|\le\varphi_s(z).
\end{equation}
\end{lemma}

\begin{proof}
\noindent\textbf{Step 1. Positivity and monotonicity of $\varphi_s$.}
We give the first-zero argument in detail. Since $\varphi_s(z_s)=1$,
the function is positive on a left neighborhood of $z_s$. If it has a
zero on $(-\infty,z_s)$, there is a largest such zero $z_0<z_s$.
Then $\varphi_s>0$ on $(z_0,z_s]$, and
$\varphi_s''=V\varphi_s>0$ there. Using $\varphi_s'(z_s)=0$,
\begin{equation}\label{eq:Phi-monotone-integral}
\varphi_s'(z)=-\int_z^{z_s}V(u)\varphi_s(u)\,du\le0,
\qquad z_0<z\le z_s.
\end{equation}
Another integration yields
\[
\varphi_s(z)=1-\int_z^{z_s}\varphi_s'(u)\,du\ge1.
\]
Letting $z\downarrow z_0$ contradicts $\varphi_s(z_0)=0$.
Hence $\varphi_s>0$ and $\varphi_s'\le0$ on the entire interval.

\noindent\textbf{Step 2. Equation for the quotient.}
Since $\varphi_s>0$, define $g=\Phi_s/\varphi_s$.
Writing $\Phi_s=\varphi_sg$, differentiation gives
\[
\Phi_s''=\varphi_s''g+2\varphi_s'g'+\varphi_sg''.
\]
Substitution into~\eqref{eq:Phi-comparison-ivps} cancels the potential
terms and yields
\begin{equation}\label{eq:Phi-quotient}
g''+2\frac{\varphi_s'}{\varphi_s}g'+a^2g=0.
\end{equation}
The initial values give
\begin{equation}\label{eq:Phi-quotient-data}
g(z_s)=1,\qquad
g'(z_s)=\frac{\Phi_s'(z_s)\varphi_s(z_s)-\Phi_s(z_s)\varphi_s'(z_s)}
 {\varphi_s(z_s)^2}=0.
\end{equation}

\noindent\textbf{Step 3. A monotone energy.}
Suppose first that $a>0$, and set
$E(z)=|g'(z)|^2+a^2|g(z)|^2$. Since $\varphi_s$ is real,
\begin{align*}
E'(z)&=2\Re(g''\overline{g'})+2a^2\Re(g'\overline g)\\[6pt]
&=2\Re\left[\left(-2\frac{\varphi_s'}{\varphi_s}g'-a^2g\right)
 \overline{g'}\right]+2a^2\Re(g'\overline g)\\[6pt]
&=-4\frac{\varphi_s'}{\varphi_s}|g'|^2\ge0.
\end{align*}
The direction $z\le z_s$ is essential: integrating from $z$ to $z_s$,
\[
E(z_s)-E(z)=-4\int_z^{z_s}
 \frac{\varphi_s'(u)}{\varphi_s(u)}|g'(u)|^2\,du\ge0.
\]
By~\eqref{eq:Phi-quotient-data}, $E(z_s)=a^2$. Therefore
\begin{equation}\label{eq:Phi-quotient-energy}
|g'(z)|^2+a^2|g(z)|^2\le a^2.
\end{equation}
Dividing by $a^2>0$ gives $|g(z)|\le1$.
If $a=0$, the initial-value problems for $\Phi_s$ and $\varphi_s$
coincide. Uniqueness gives $\Phi_s=\varphi_s$, so $g=1$ directly.

\noindent\textbf{Step 4. Conclusion.}
For every $a\ge0$, $|g|\le1$, and thus
$|\Phi_s|=\varphi_s|g|\le\varphi_s$, proving
\eqref{eq:Phi-comparison}.
\end{proof}

\begin{proof}[Proof of Theorem~\ref{thm:Phi}]
For clarity, we retain the explicit derivative calculation behind the
zero-energy bound. From~\eqref{eq:zero-energy-solutions},
\begin{align*}
\varphi_s'(z)
&=\frac{z}{\sqrt{1+z^2}\sqrt{1+z_s^2}}
 \bigl[1-z_s(\arctan z-\arctan z_s)\bigr]
 -\frac{z_s}{\sqrt{1+z^2}\sqrt{1+z_s^2}}\\[6pt]
&=\frac{z-z_s+zz_s(\arctan z_s-\arctan z)}
 {\sqrt{1+z^2}\sqrt{1+z_s^2}}.
\end{align*}
Since $\varphi_s''=V\varphi_s>0$, $\varphi_s'$ is increasing and
\[
\lim_{z\to-\infty}\varphi_s'(z)
=-\frac{1+z_s(\arctan z_s+\pi/2)}{\sqrt{1+z_s^2}}.
\]
Together with $\varphi_s'(z_s)=0$ and
$1+z_s(\arctan z_s+\pi/2)\le1+\pi|z_s|$, this gives
\[
0\le-\varphi_s'(z)\le\frac{1+\pi|z_s|}{\sqrt{1+z_s^2}}.
\]
Using $\varphi_s(z_s)=1$, we find
\begin{align*}
\varphi_s(z)
&=1-\int_z^{z_s}\varphi_s'(u)\,du
=1+\int_z^{z_s}[-\varphi_s'(u)]\,du\\
&\le1+(z_s-z)\frac{1+\pi|z_s|}{\sqrt{1+z_s^2}}.
\end{align*}
Lemma~\ref{lem:Phi-comparison} proves~\eqref{eq:Phi-value-bound}.

For the derivative bound, first assume $a>0$. Variation of constants
for $\Phi_s''+a^2\Phi_s=V\Phi_s$, integrated backward from $z_s$, gives
\begin{equation}\label{eq:Phi-Volterra}
\Phi_s(z)=\cos(a(z-z_s))
 +\int_z^{z_s}\frac{\sin(a(u-z))}{a}V(u)\Phi_s(u)\,du.
\end{equation}
Differentiating, the lower-limit boundary term vanishes because
$\sin0=0$, and
\[
\Phi_s'(z)=-a\sin(a(z-z_s))
 -\int_z^{z_s}\cos(a(u-z))V(u)\Phi_s(u)\,du.
\]
By the comparison lemma,
\[
|\Phi_s'(z)|\le a+\int_z^{z_s}V(u)\varphi_s(u)\,du
=a-\varphi_s'(z),
\]
which proves~\eqref{eq:Phi-derivative-bound}. If $a=0$, uniqueness gives
$\Phi_s=\varphi_s$, and the same conclusion follows from the
zero-energy derivative bound.
\end{proof}

\subsection{Estimate for \texorpdfstring{$\Psi_s$}{Psi-s}}

\begin{proposition}[Bounds for $\Psi_s$]\label{thm:Psi}
For every $a\ge0$ and $z\le z_s$,
\begin{align}
|\Psi_s(z)|&\le\pi(z_s-z)\sqrt{1+z_s^2},\label{eq:Psi-value-bound}\\[6pt]
|\Psi_s'(z)|&\le\pi\sqrt{1+z_s^2}.\label{eq:Psi-derivative-bound}
\end{align}
More precisely, $|\Psi_s(z)|\le-\psi_s(z)$ and
$|\Psi_s'(z)|\le\psi_s'(z)$ on this interval.
\end{proposition}

The comparison mechanism is the same as for $\Phi_s$: the quotient
$g=\Psi_s/\psi_s$ satisfies
$g''+2(\psi_s'/\psi_s)g'+a^2g=0$, and its energy increases as $z$
increases toward $z_s$. Here both numerator and denominator vanish at
$z_s$, so the endpoint values of the quotient must be justified. We retain
the detailed argument, including the Taylor expansion and the Volterra
derivative calculation.

\begin{proof}
\noindent\textbf{Step 1. Construction and sign properties of the comparison solution.}
Consider
\begin{equation}\label{eq:Psi-zero-ivp}
\psi_s''-V\psi_s=0,\qquad\psi_s(z_s)=0,\quad\psi_s'(z_s)=1.
\end{equation}
The two solutions $f_1,f_2$ above give
\begin{equation}\label{eq:Psi-zero-explicit}
\psi_s(z)=\sqrt{1+z_s^2}\sqrt{1+z^2}
 (\arctan z-\arctan z_s).
\end{equation}
Since arctangent is strictly increasing,
$\psi_s(z)<0$ for $z<z_s$, and $\psi_s(z_s)=0$.
The comparison equation gives $\psi_s''=V\psi_s<0$, hence
$\psi_s'$ decreases as $z$ increases and
\[
\psi_s'(z)\ge\psi_s'(z_s)=1>0\qquad(z\le z_s).
\]
Differentiating~\eqref{eq:Psi-zero-explicit},
\[
\psi_s'(z)=\sqrt{1+z_s^2}
 \frac{1+z(\arctan z-\arctan z_s)}{\sqrt{1+z^2}}.
\]
Its limit at $-\infty$ is
\[
\lim_{u\to-\infty}\psi_s'(u)
=\sqrt{1+z_s^2}(\arctan z_s+\pi/2)
\le\pi\sqrt{1+z_s^2}.
\]
We have proved
\begin{equation}\label{eq:Psi-zero-derivative}
1\le\psi_s'(z)\le\pi\sqrt{1+z_s^2},\qquad z\le z_s.
\end{equation}
Since $\psi_s(z_s)=0$, integration gives
\begin{equation}\label{eq:Psi-zero-value}
-\psi_s(z)=\int_z^{z_s}\psi_s'(u)\,du
\le\pi(z_s-z)\sqrt{1+z_s^2}.
\end{equation}

\noindent\textbf{Step 2. The quotient and its endpoint at $z_s$.}
For $z<z_s$, define $g(z)=\Psi_s(z)/\psi_s(z)$.
The denominator is nonzero there. From the equations and the initial data,
\[
\Psi_s''(z_s)=\psi_s''(z_s)=0,\qquad
\Psi_s'''(z_s)=V(z_s)-a^2,\quad\psi_s'''(z_s)=V(z_s).
\]
Writing $h=z-z_s$, Taylor's theorem gives
\begin{align*}
\Psi_s(z_s+h)&=h+\frac{V(z_s)-a^2}{6}h^3+O(h^4),\\[6pt]
\psi_s(z_s+h)&=h+\frac{V(z_s)}6h^3+O(h^4).
\end{align*}
Since the solutions are smooth, the quotient extends smoothly across the
simple common zero. In particular,
\begin{equation}\label{eq:Psi-quotient-Taylor}
g(z_s+h)=1-\frac{a^2}{6}h^2+O(h^3),\qquad
g(z_s)=1,\quad g'(z_s)=0.
\end{equation}
Substituting $\Psi_s=\psi_sg$ into~\eqref{eq:scalar-equation} gives
\[
\psi_s''g+2\psi_s'g'+\psi_sg''+(a^2-V)\psi_sg=0.
\]
Using $\psi_s''=V\psi_s$ and dividing by $\psi_s\ne0$ on $z<z_s$,
\begin{equation}\label{eq:Psi-quotient}
g''+2\frac{\psi_s'}{\psi_s}g'+a^2g=0.
\end{equation}

\noindent\textbf{Step 3. A monotone energy and comparison.}
Assume $a>0$ and set $E=|g'|^2+a^2|g|^2$. Direct differentiation yields
\begin{align*}
E'&=2\Re(g''\overline{g'})+2a^2\Re(g'\overline g)\\[6pt]
&=2\Re\left[\left(-2\frac{\psi_s'}{\psi_s}g'-a^2g\right)
 \overline{g'}\right]+2a^2\Re(g'\overline g)\\[6pt]
&=-4\frac{\psi_s'}{\psi_s}|g'|^2\ge0,
\end{align*}
because $\psi_s'>0$ and $\psi_s<0$ for $z<z_s$.
For $z<r<z_s$, it follows that $E(z)\le E(r)$.
Let $r\uparrow z_s$ and use~\eqref{eq:Psi-quotient-Taylor} to obtain
\[
E(z)\le\lim_{r\uparrow z_s}E(r)
=|g'(z_s)|^2+a^2|g(z_s)|^2=a^2.
\]
Hence $|g(z)|\le1$. If $a=0$, the initial-value problems for $\Psi_s$
and $\psi_s$ coincide, so uniqueness gives $\Psi_s=\psi_s$ and $g=1$.
Thus, for every $a\ge0$,
\begin{equation}\label{eq:Psi-comparison}
|\Psi_s(z)|=|\psi_s(z)|\,|g(z)|\le-\psi_s(z),\qquad z\le z_s.
\end{equation}
Combining~\eqref{eq:Psi-comparison} with~\eqref{eq:Psi-zero-value} proves
\eqref{eq:Psi-value-bound}.

\noindent\textbf{Step 4. Derivative bound from the Volterra formula.}
For $a>0$, rewriting the equation as $\Psi_s''+a^2\Psi_s=V\Psi_s$
and integrating backward from $z_s$ gives
\begin{equation}\label{eq:Psi-Volterra}
\Psi_s(z)=\frac{\sin(a(z-z_s))}{a}
 +\int_z^{z_s}\frac{\sin(a(u-z))}{a}V(u)\Psi_s(u)\,du.
\end{equation}
Differentiating with respect to $z$, the lower-limit term vanishes, and
\begin{equation}\label{eq:Psi-Volterra-derivative}
\Psi_s'(z)=\cos(a(z-z_s))
 -\int_z^{z_s}\cos(a(u-z))V(u)\Psi_s(u)\,du.
\end{equation}
Taking absolute values, using $V\ge0$ and~\eqref{eq:Psi-comparison},
\begin{align*}
|\Psi_s'(z)|
&\le1+\int_z^{z_s}V(u)|\Psi_s(u)|\,du\\[6pt]
&\le1+\int_z^{z_s}V(u)[-\psi_s(u)]\,du.
\end{align*}
But $\psi_s''=V\psi_s$ and $\psi_s'(z_s)=1$, so
\[
\psi_s'(z)=1-\int_z^{z_s}\psi_s''(u)\,du
=1+\int_z^{z_s}V(u)[-\psi_s(u)]\,du.
\]
Therefore
\[
|\Psi_s'(z)|\le\psi_s'(z)\le\pi\sqrt{1+z_s^2}.
\]
If $a=0$, then $\Psi_s=\psi_s$, and the same bound follows directly
from~\eqref{eq:Psi-zero-derivative}. This proves
\eqref{eq:Psi-derivative-bound} and completes the proof.
\end{proof}


\end{document}